\documentclass[11pt]{article}
\usepackage[margin=1in]{geometry}
\usepackage[pdftex]{graphicx}
\usepackage{epstopdf}
\usepackage{multirow}
\usepackage{setspace}
\usepackage{pdfpages}
\usepackage{combelow}
\usepackage{hyperref}
\usepackage{sectsty}
\usepackage{amsmath}
\usepackage{amsthm}
\usepackage{amssymb}
\usepackage{xcolor}
\usepackage{tikz}      
\usepackage{tikz-cd}
\usepackage{graphicx}
\usepackage{mathdots}
\usepackage{subcaption}
\usepackage{enumitem}
\usepackage{float}
\usepackage{amscd}
\usepackage{comment}
\usepackage{mathtools}
\usepackage{combelow}

\usetikzlibrary{calc,babel} %

\usetikzlibrary{decorations.pathreplacing}
\usetikzlibrary{cd}

\newtheorem{theorem}{Theorem}

\newtheorem{definition}{Definition}
\newtheorem{proposition}[theorem]{Proposition}
\newtheorem{lemma}[theorem]{Lemma}

\newtheorem{conjecture}[theorem]{Conjecture}
\newtheorem{corollary}[theorem]{Corollary}
\newtheorem{remark}[theorem]{Remark}

\newcommand{\BK}{\mathbb{K}}
\newcommand{\BC}{\mathbb{C}}
\newcommand{\BN}{\mathbb{N}}

\newcommand{\BZ}{\mathbb{Z}}
\newcommand{\BG}{\mathbb{G}}
\newcommand{\BP}{\mathbb{P}}

\newcommand{\mE}{\mathcal{M}_e}
\newcommand{\mD}{\mathcal{M}_d}
\newcommand{\mEsmootht}{\mathcal{M}^{\operatorname{sm}}_e}
\newcommand{\mDsmooth}{\mathcal{M}^{\operatorname{sm}}_d}
\newcommand{\m}{\mathcal{M}}
\newcommand{\univS}{\mathcal{U}}
\newcommand{\univC}{\mathcal{F}}

\newcommand{\z}{\mathfrak{Z}}
\newcommand{\linebundle}{\mathcal{L}}

\newcommand{\poincareED}{\mathcal{P}_{e,d}}
\newcommand{\poincareDE}{\mathcal{P}_{d,e}}
\newcommand{\qtilde}{\omega_{\mathcal{C}/B}}
\newcommand{\Etilde}{\widetilde{E}}

\newcommand{\dercat}{\operatorname{D^b}}
\newcommand{\perf}{\operatorname{Perf}}

\title{The elliptic Hall algebra and quarter turns on compactified Jacobians}
\author{Niccolò Giacomini}
\date{}

\tikzset{
  curve/.style={
    settings={#1},
    to path={
      (\tikztostart)
      .. controls ($(\tikztostart)!\pv{pos}!(\tikztotarget)!\pv{height}!270:(\tikztotarget)$)
      and ($(\tikztostart)!1-\pv{pos}!(\tikztotarget)!\pv{height}!270:(\tikztotarget)$)
      .. (\tikztotarget)\tikztonodes
    },
  },
  settings/.code={%
    \tikzset{quiver/.cd,#1}%
    \def\pv##1{\pgfkeysvalueof{/tikz/quiver/##1}}%
  },
  quiver/.cd,
  pos/.initial=0.35,
  height/.initial=0,
}

\begin{document}
    \maketitle

    \begin{abstract}
    \noindent This paper proposes a precise relation between two different symmetries. On the one hand we have a Fourier--Mukai autoequivalence of the derived category of relative compactified Jacobians whose kernel object is Arinkin's sheaf \cite{arinkin2010autodualitycompactifiedjacobianscurves}. On the other hand we have an automorphism of the elliptic Hall algebra $\mathbb{E}$ induced by a $90$ degree rotation of a particular set of generators. We define operators on the derived category of relative compactified Jacobians which conjecturally induce a categorical action of $\mathbb{E}$. This action is expected to intertwine the aforementioned symmetries under a generalized Hecke--Wilson compatibility. We give precise formulations of these statements and we prove them over the locus of smooth curves. 
\end{abstract}

\bigskip

\tableofcontents

\section{Introduction}

\subsection{Historical motivation and context}
Let $C$ be a smooth projective curve of genus $g_0$ and let $G$ be a reductive group. A \textit{Higgs bundle} on $C$ is a pair $(E,\phi)$ where $E$ is a $G$--bundle and $\phi \in H^0(C,\operatorname{ad}(E) \otimes \omega_C)$ is a section of the adjoint bundle of $E$ twisted by the canonical bundle of $C$. Let $Higgs_{G}$ be the moduli space of Higgs bundles. Hitchin \cite{Hitchin_1987} introduced a map
\[
    h \colon Higgs_{G} \longrightarrow A 
\]
which in the case $G= GL_r$ is presented by taking the characteristic polynomial
\begin{equation}\label{eqn : hitchin map}
    (E,\phi) \longmapsto \det(x-\phi) \in A = \bigoplus_{i=1}^rH^0(C,\omega_C^{\otimes i}) 
\end{equation}
The above Hitchin map $h$ is an algebraic completely integrable Hamiltonian system and is proper, thus the generic fiber is isomorphic to a compact torus. Mirror symmetry \cite{MR1403918} and Langlands duality \cite{beilinsondrinfeld} are historically intertwined with the Hitchin system. The starting point was in 2003, when Hausel--Thaddeus \cite{MR1990670} observed that for $G=GL_r$ or $SL_r$ the generic fibers of
\begin{equation}\label{eqn : common hitchin base}
    Higgs_G \xrightarrow{h} A \xleftarrow{h^\vee} Higgs_{G^\vee}
\end{equation}
are dual abelian varieties, where $G^\vee$ denotes the Langlands dual group of $G$. This led to a \textit{topological mirror symmetry conjecture}, predicting certain symmetries in the Hodge numbers of $Higgs_G$ and $Higgs_{G^\vee}$. This conjecture was proven by Groechenig--Wyss--Ziegler \cite{MR4127904, MR4121158}, and later on by Maulik--Shen \cite{MR4304301} following the suggestions of Ngô \cite{MR2653248}. In 2007 Kapustin--Witten \cite{kapustin2007electricmagneticdualitygeometriclanglands} proposed an incarnation of Kontsevich's \textit{homological mirror symmetry} by conjecturing an equivalence between the derived category of $Higgs_G$ and the Fukaya category of the de Rham moduli spaces of flat $G^\vee$--connections on $C$. Later, Donagi--Pantev \cite{donagi2011langlandsdualityhitchinsystems} formulated a classical approximation of this equivalence as
 \begin{equation}\label{eqn : donagi pantev}
     \Phi \colon \operatorname{D}^b(Higgs_G) \cong \operatorname{D}^b(Higgs_{G^\vee})
 \end{equation}
 In particular the equivalence $\Phi$ should be relative to the common Hitchin base \eqref{eqn : common hitchin base}, and it should intertwine two distinguished Hecke and Wilson operators, as already predicted by \cite{beilinsondrinfeld}. Finally, a different formulation of the duality has been proposed by Pădurariu--Toda \cite{pad.toda.dolbeault} and recently proved by Toda \cite{toda2026dolbeaultgeometriclanglandstypeconjecture} \cite{toda2026proofdolbeaultgeometriclanglands}. \newline

 \noindent One of the main motivations of this paper is the work of Hausel--Hitchin \cite{Hausel_2022}, where the authors propose definitions of a family of generalized Hecke $H^\mu$ and Wilson $W^\mu$ operators, as $\mu$ varies in the weight lattice of $G$. Moreover, they conjecture a relation of the form
 \begin{equation}\label{eqn : hausel hitchin}
    \Phi \circ H^\mu = W^\mu \circ \Phi
 \end{equation}
 where $\Phi$ is the equivalence \eqref{eqn : donagi pantev}. We focus on the case $G=GL_r$, where an  equivalence \eqref{eqn : donagi pantev} satisfying the aforementioned Hecke--Wilson compatibility has been constructed by Arinkin \cite{arinkin2010autodualitycompactifiedjacobianscurves} and Groechenig \cite{groechenig2018moduliflatconnectionspositive} over the \textit{elliptic locus} $Higgs^{ell}_{GL_r} \subset Higgs_{GL_r}$. We construct generalized Hecke and Wilson operators in terms of a categorical representation of the elliptic Hall algebra $\mathbb{E}$ of Burban--Schiffmann\cite{Burban_2012}. Under this point of view, equation \eqref{eqn : hausel hitchin} recovers a well--known symmetry of the algebra $\mathbb{E}$, as we now explain.

 \subsection{Operators}
The Beauville--Narasimhan--Ramanan \cite{Ramanan1989} correspondence identifies the restriction of the Hitchin map \eqref{eqn : hitchin map} to the elliptic locus $\operatorname{Higgs}^{ell}_{GL_r}$ with the relative compactified Jacobian of a family of integral curves on the surface $S = \BP(\mathcal{O}_C \oplus \omega_C)$. Starting from this observation, we zoom out of the context of the previous Subsection, and we consider the following setup. Let $S$ be a smooth projective surface, and let
    \begin{equation}\label{eqn : intro family of curves}
    \begin{tikzcd}
	{\mathcal{C}} & S \\
	B
	\arrow["{\operatorname{ev}}", from=1-1, to=1-2]
	\arrow["f", from=1-1, to=2-1]
    \end{tikzcd}
    \end{equation}
be a flat family of integral curves on $S$, where we assume the base $B$ to be smooth and $\operatorname{ev} \colon \mathcal{C} \rightarrow S$ is the natural evaluation map. In particular, for any $b \in B$, we can see the fiber $\mathcal{C}_b = f^{-1}(b)$ as an integral curve in $S$. For an integer $d$, we can consider the relative Picard scheme $ {\operatorname{Pic}}_d(\mathcal{C}/B) \rightarrow B$ of the family $\mathcal{C}/B$, which parametraises degree $d$ line bundles on the fibers of the family \eqref{eqn : intro family of curves}. Due to the singularities of the curves in the family $\mathcal{C}/B$, the scheme ${\operatorname{Pic}}_d(\mathcal{C}/B)$ needs not be proper over $B$. In order to solve this issue, we recall in Subsection \ref{subsec : relative compactified jacobians} the definition of the relative compactified Picard scheme of degree $d$ of the family $\mathcal{C}/B$
\begin{equation}\label{eqn : intro relative pic}
    \overline{\operatorname{Pic}}_d(\mathcal{C}/B) \rightarrow B
\end{equation}
 We present the main features of this space -- see \cite{melo2015finecompactifiedjacobiansreduced} for more details.
 \begin{enumerate}
     \item $ \overline{\operatorname{Pic}}_d(\mathcal{C}/B)$ parametraises all possible limits of line bundles along the family $\mathcal{C}/B$. These are rank--1 torsion--free sheaves on the fibers of the family, as in Definition \ref{def : rk one torsion--free sheaf}. 
     \item The morphism \eqref{eqn : intro relative pic} is flat and proper. The fiber of \eqref{eqn : intro relative pic} at $b \in B$ is the compactified Picard scheme $\overline{\operatorname{Pic}}_d(\mathcal{C}_b)$ of the curve $\mathcal{C}_b$ lying in the family \eqref{eqn : intro family of curves} -- see Subsection \ref{subsec : compactified pic int curv}. In particular, the fibers of \eqref{eqn : intro relative pic}  at smooth curves are smooth compact abelian varieties. 
     \item $\overline{\operatorname{Pic}}_d(\mathcal{C}/B)$ has at worst lci singularities
     \item\label{itm : we can see these as sheaves on S} Under the evaluation map in \eqref{eqn : intro family of curves} the closed points of $\overline{{\operatorname{Pic}}}_d(\mathcal{C}/B)$ correspond to sheaves on the surface $S$. That is, the scheme $\overline{{\operatorname{Pic}}}_d(\mathcal{C}/B)$ is a moduli space of torsion sheaves on the surface $S$ with integral support. 
 \end{enumerate}

 \noindent In the following we denote by $L$ the sheaf parametrized by a point in $\overline{{\operatorname{Pic}}}_d(\mathcal{C}/B)$. More specifically, thanks to item \ref{itm : we can see these as sheaves on S}, we consider $L$ as a sheaf on $S$. By exploiting these features of the scheme \eqref{eqn : intro relative pic}, we can define a number of operators.

 \hspace{1 cm}

\noindent \textbf{Relative Arinkin sheaf. }Arinkin showed that the relative Poincaré line bundle defined on ${\operatorname{Pic}}_d(\mathcal{C}/B) \times _B {\operatorname{Pic}}_e(\mathcal{C}/B)$ extends to a well defined sheaf $\poincareDE \in \operatorname{Coh}(\overline{\operatorname{Pic}}_d(\mathcal{C}/B) \times_B \overline{\operatorname{Pic}}_e(\mathcal{C}/B))$. Then, the Fourier--Mukai transform with kernel object $\poincareDE$
\[
    \Phi_{d,e} \colon \operatorname{D^b}(\overline{{\operatorname{Pic}}}_d(\mathcal{C}/B)) \longrightarrow  \operatorname{D^b}(\overline{{\operatorname{Pic}}}_e(\mathcal{C}/B))
\]
is an equivalence. We recall this construction in Proposition \ref{prop : prop 2.28 in toda}. Under the aforementioned Beauville--Narasimhan--Ramanan correspondence, this realises the equivalence \eqref{eqn : donagi pantev} in the case of $Higgs_{GL_r}^{ell}$. 

\hspace{1 cm}

\noindent \textbf{Generalized Wilson and Hecke operators. }Our construction of operators follows the general philosophy that the cohomological Hall algebran of zero--dimensional sheaves on a smooth surface $S$ acts on the derived category of moduli spaces of stable sheaves on $S$ \cite{diaconescu2026cohomologicalhallalgebrasonedimensional, mmsv23}. Recently, a similar approach was applied to the context of Higgs bundles in order to prove the P=W conjecture \cite{hausel2025pwmathcalh2}. We follow \cite{neguţ2022heckecorrespondencessmoothmoduli,  neguţ2021shufflealgebrasassociatedsurfaces, neguţ2021walgebrasassociatedsurfaces}. We define -- see Definition \ref{def : Hecke correspondences} -- spaces of Hecke modifications
\[
    \z_1 =\Big\{ (L_0 \subset_x L_1) \Big\}
\]
\[
    \z_2^\bullet =\Big\{ (L_0 \subset_x L_1 \subset_x L_2) \Big\}
\]
where the notation $L'\subset_x L$ means that the sheaves $L',L$ lie in a short exact sequence
\[
    0 \rightarrow L'\rightarrow L \rightarrow \BC_x \rightarrow 0
\]
in $\operatorname{Coh}(S)$, where $\BC_x$ is the skyscraper sheaf of $x \in S$. Furthermore, we define forgetful maps
\begin{equation}\label{eqn : intro maps z1}
\begin{tikzcd}
	& {\z_1} &&& {(L_0 \subset_x L_1)} & \\
	{\overline{\operatorname{Pic}}_d(\mathcal{C}/B)} & S & {\overline{\operatorname{Pic}}_{d+1}(\mathcal{C}/B)} & {L_0} & x & {L_1}
	\arrow["{\pi_+}"', from=1-2, to=2-1]
	\arrow["{\pi_S}", from=1-2, to=2-2]
	\arrow["{\pi_-}", from=1-2, to=2-3]
	\arrow[maps to, from=1-5, to=2-4]
	\arrow[maps to, from=1-5, to=2-5]
	\arrow[maps to, from=1-5, to=2-6]
\end{tikzcd}\end{equation}
and
\begin{equation}\label{eqn : intro maps z2}
    \begin{tikzcd}
	& {\z_2^\bullet} &&& {(L_0 \subset_x L_1\subset_x L_2)} & \\
	{\z_1} && {\z_1} & {(L_0 \subset_x L_1)} && {(L_1 \subset_x L_2)}
	\arrow["{p_+}"', from=1-2, to=2-1]
	\arrow["{p_-}", from=1-2, to=2-3]
	\arrow[maps to, from=1-5, to=2-4]
	\arrow[maps to, from=1-5, to=2-6]
\end{tikzcd}
\end{equation}

\noindent The main result of Subsection \ref{subsec : correspondences} is the following.

\begin{proposition}[Corollary\ref{cor : proper and lci}]\label{prop : intro prop lci and proper}
    The maps $\pi_\pm$ and $p_\pm$ from \eqref{eqn : intro maps z1} and $\eqref{eqn : intro maps z2}$ are proper and lci.
\end{proposition}

\noindent Consider the diagram
\[
\begin{tikzcd}
	&& {\z_2^\bullet} && {\z_2^\bullet} & \cdots & {\z_2^\bullet} && \\
	& {\z_1} && {\z_1} &&&& {\z_1} \\
	\overline{\operatorname{Pic}}_d(\mathcal{C}/B) &&&&&&&& {\overline{\operatorname{Pic}}_{d-n}(\mathcal{C}/B)\times S}
	\arrow["{p_-}"', from=1-3, to=2-2]
	\arrow["{p_+}", from=1-3, to=2-4]
	\arrow["{p_-}"', from=1-5, to=2-4]
	\arrow["{p_+}", from=1-7, to=2-8]
	\arrow["{\pi_-}"', from=2-2, to=3-1]
	\arrow["{\pi_+ \times \pi_S}", from=2-8, to=3-9]
\end{tikzcd}
\]
In light of Proposition \ref{prop : intro prop lci and proper} we can take an arbitrary sequence $l_1,\dots,l_n \in \BZ$ and define functors
\begin{equation}\label{eqn : into e}
    e_{(l_1,\dots,l_n)} \colon \operatorname{D^b}(\overline{\operatorname{Pic}}_d(\mathcal{C}/B)) \longrightarrow \operatorname{D^b}(\overline{\operatorname{Pic}}_{d-n}(\mathcal{C}/B) \times S)
\end{equation}
as the composition
\[\begin{tikzcd}
	{\dercat(\z_1)} & {\dercat(\z_1)} & {\dercat(\z_1)} & \cdots & {\dercat(\z_1)} &   {\dercat(\z_1)} \\
	{ \dercat(\overline{\operatorname{Pic}}_d(\mathcal{C}/B))} &&&&& {\dercat(\overline{\operatorname{Pic}}_{d-n}(\mathcal{C}/B)\times S)}
	\arrow["{\otimes \linebundle^{l_n}}", from=1-1, to=1-2]
	\arrow["{p_{+*}p_-^*}", from=1-2, to=1-3]
	\arrow["{\otimes \linebundle^{l_1}}", from=1-5, to=1-6]
	\arrow["{(\pi_+ \times \pi_S)_*}", from=1-6, to=2-6]
	\arrow["{\pi^*_-}", from=2-1, to=1-1]
\end{tikzcd}\]
where $\linebundle$ is the tautological line bundle on $\z_1$ whose fiber above a closed point $(L_0 \subset_xL_1)$ is $\Gamma(S,L_1/L_0)$ -- see Definition \ref{def : Hecke correspondences}. By reversing the role of pullbacks and pushforward in the above diagram, we can similarly define operators
\begin{equation}\label{eqn : into f}
    f_{(l_1,\dots,l_n)} \colon \operatorname{D^b}(\overline{\operatorname{Pic}}_d(\mathcal{C}/B)) \longrightarrow \operatorname{D^b}(\overline{\operatorname{Pic}}_{d+n}(\mathcal{C}/B) \times S)
\end{equation}
Observe that the same definition yields operators \eqref{eqn : into e} and \eqref{eqn : into f} on perfect complexes.

\begin{remark}[See Remarks \ref{rmk : curve vs surface} and \ref{rmk : Enk adds k to the weight}]
    We stress the fact that the interpretation of $\overline{\operatorname{Pic}}_d(\mathcal{C}/B))$ as a moduli space of sheaves on the smooth surface $S$ is essential to the proof of Proposition \ref{prop : intro prop lci and proper}. Nonetheless, the family \eqref{eqn : family of curves} can be simply the embedding of an integral curve $X \hookrightarrow S$. In this case, our construction yields "surface valued operators" on the compactified Picard scheme of the curve $X$. This is reminiscent of the constructions of Rennemo \cite{MR3807309} and Kivinen \cite{MR4009172}.
\end{remark}

\subsection{Generalized Hecke--Wilson correspondence}
In Definition \ref{def : enk} we present a family of functors $   \{E_{n,k}\}_{(n,k)\in \BZ^2-\{(0,0)\}}$ on the derived category of the space $\overline{\operatorname{Pic}}(\mathcal{C}/B)= \bigsqcup _d \overline{\operatorname{Pic}}_d(\mathcal{C}/B)$, where we let the degree vary. This follows closely the treatment in \cite{neguţ2021walgebrasassociatedsurfaces}.  
\begin{itemize}
    \item If $n>0$, $E_{n,k}$ is the functor $\omega_S^{\operatorname{gcd}(n,k)-1} \otimes f_{(l_1,\dots,l_n)}$, where we set 
    \begin{equation}\label{eqn : intro li}
        l_i= \left\lceil\frac{ k i}{n} \right\rceil - \left\lceil\frac{ k (i-1)}{n} \right\rceil  + \delta_i^n - \delta_i^1 
    \end{equation}
    Moreover we define $E_{-n,k}$ as the functor $\omega_S^{\operatorname{gcd}(n,k)-1} \otimes e_{(l_1,\dots,l_n)}$, where we set again \eqref{eqn : intro li}.

    \item $E_{0,k}$ is given by tensoring with a tautological sheaf dependent on $k$.
\end{itemize}
In light of the results in \cite{neguţ2022heckecorrespondencessmoothmoduli}, the operators $\{E_{n,k}\}$ are expected to induce a categorical action of the elliptic Hall algebra $\mathbb{E}$ on the derived category of the space $\overline{\operatorname{Pic}}(\mathcal{C}/B)= \bigsqcup _d \overline{\operatorname{Pic}}_d(\mathcal{C}/B)$, in the sense of  Definition 4.14 in \cite{neguţ2022heckecorrespondencessmoothmoduli}. More specifically, the elliptic Hall algebra has a set of generators $\{e_{n,k}\}_{(n,k)\in \BZ^2-\{(0,0)\}}$ characterized by the property that the $90$ degrees rotation
\[
    e_{n,k} \longmapsto e_{-k,n}
\]
induces an automorphism of $\mathbb{E}$ \cite{Burban_2012,schiffmann2009lectureshallalgebras}. We expect the functors $E_{n,k}$ to recover the action of these operators $e_{n,k}$. Moreover, we formulate a version of the Hecke--Wilson compatibility \eqref{eqn : hausel hitchin} in terms of this action.

\begin{conjecture}[Conjecture \ref{conj 2}]\label{conj : intro conj 2}

There is an isomorphism 
    \begin{equation}
    (\Phi_{d + n,e} \times \operatorname{Id}_{S}) \circ E_{ n , k} \cong E_{ - k,  n} \circ \Phi_{d, e + k}
    \end{equation}
    of functors
    \[
        \dercat(\overline{\operatorname{Pic}}_d(\mathcal{C}/B)) \longrightarrow \dercat(\overline{\operatorname{Pic}}_e(\mathcal{C}/B) \times S)
    \]
    for all $e,d,n,k \in \BZ$.

\end{conjecture}

\noindent The statement of the above Conjecture is illustrated in Picture \ref{eqn : picture}, where we also remark that the operators $\{E_{n,0}\}$ and $\{E_{0,k}\}$ in the coordinate axis generate subalgebras of $\mathbb{E}$. The picture also explains the name "quarter turn" which we use for the equivalence $\Phi$. Conjecture \ref{conj : intro conj 2} has been proven by Groechenig \cite{groechenig2018moduliflatconnectionspositive}, and generalized by Toda \cite{toda2026proofdolbeaultgeometriclanglands} for the cases $n = \pm 1, k=0$. The main result of this paper is that our isomorphism holds if the family \eqref{eqn : intro family of curves} is smooth. In such case, we restrict the operators $E_{n,k}$ along the evaluation map in \eqref{eqn : intro family of curves} and we get 
\[
    \Etilde_{n,k} \colon \dercat (\overline{\operatorname{Pic}}_d(\mathcal{C}/B)) \longrightarrow\dercat(\overline{\operatorname{Pic}}_{d+n}(\mathcal{C}/B)\times_B \mathcal{C})
\]
See Definition \ref{def : etildas}.

\begin{theorem}[Theorem \ref{thm}]\label{thm : intro}
    If the family \eqref{eqn : intro family of curves} is smooth, we have an isomorphism 
    \begin{equation}\label{eqn : thm equation}
    (\Phi_{d + n,e} \times \operatorname{Id_{\mathcal{C}}}) \circ \Etilde_{ n , k} \cong \Etilde_{ - k,  n} \circ \Phi_{d, e + k}
    \end{equation}
    of functors
    \[
       \dercat (\overline{\operatorname{Pic}}_d(\mathcal{C}/B)) \longrightarrow\dercat(\overline{\operatorname{Pic}}_e(\mathcal{C}/B)\times_B \mathcal{C})
    \]
\end{theorem}

\noindent Theorem \ref{thm : intro} can be phrased by saying that Conjecture \ref{conj : intro conj 2} holds over the open locus in the base $B$ which parametraises smooth curves. It thus provides a strong evidence to the Conjecture.

\begin{equation}\label{eqn : picture}
    \includegraphics{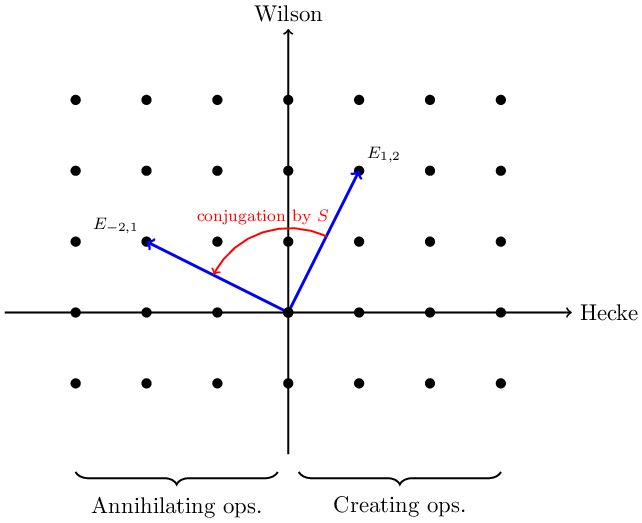}
\end{equation}

\hspace{2 cm}

\noindent \textbf{Acknowledgments. }First I would like to thank my advisor Andrei Negu\cb{t} for suggesting this problem, which arose during a conversation he had with Tamas Hausel. I also want to thank Tudor Pădurariu for pointing out the paper \cite{groechenig2018moduliflatconnectionspositive}. I thank Junliang Shen for useful discussions about relative compactified Jacobians of families of curves. Furthermore, I want to thank 
Duiliu Emanuel Diaconescu for sharing his perspective on "surface valued operators" on singular curves. Moreover, I want to thank Roman Gonin, Elsa Maneval, Luca Morstabilini, Ana Pavlakovic, Archi Kaushik,  Francesco Sala, Sebastian Schlegel Mejia and Yu Zhao for interesting and stimulating conversations.\newline

\noindent \textbf{AI disclosure. }ChatGPT was used during the final stages of this project for proofreading and finding references.

\subsection{Notations and conventions}

\noindent \textbf{Base field. }All the schemes and stacks in this paper are defined over the field of complex numbers $\BC$. \newline
    
\noindent \textbf{Derived category and perfect complexes. }For a scheme or stack $X$, we denote as $\dercat(X)$ the bounded derived category of coherent sheaves on $X$, and we denote as $\perf(X)$ the category of perfect complexes on $X$. We also let $\operatorname{Coh}(X)$ to be the heart of the standard t--structure in $\dercat(X)$. If $X$ is (quasi)projective the natural inclusion functor 
    \[
        \perf(X) \hookrightarrow \dercat(X)
    \]
is an embedding, and it is an equivalence if $X$ is smooth. Finally, in general we have isomorphisms
\[
    \dercat(X \times Y) \cong \dercat(X) \otimes \dercat(Y) \quad \text{ and } \quad \perf(X \times Y) \cong \perf(X) \otimes \perf(Y)
\]\newline

\noindent \textbf{Operations.} Let $f \colon X \rightarrow Y$ be a morphism of schemes or stacks. We have associated functors
\begin{itemize}
    \item $f_* \colon \dercat(X) \rightarrow\dercat(Y)$ if $f$ is proper
    \item $f_* \colon \perf(X) \rightarrow\perf(Y)$ if $f$ is proper and lci
    \item $f^* \colon \dercat(Y) \rightarrow\dercat(X)$ if $f$ has finite Tor--dimension
    \item $f^* \colon \perf(Y) \rightarrow\perf(X)$ for any $f$
\end{itemize}

\noindent If $\mathcal{E} \in \dercat(X\times Y)$ (resp $\perf(X \times Y)$) and $\mathcal{F} \in \dercat(X)$ (resp. $\perf(X)$) we will denote as $\mathcal{E} \boxtimes \mathcal{F} = \mathcal{E} \otimes p_X^*\mathcal{F}$, where $p_X \colon X \times Y \rightarrow X$ is the standard projection. Finally, if $X$ is lci, we have a duality equivalence
\begin{equation} \label{eqn : notation duality}
    \mathbb{D}_X \colon \dercat(X)^{\operatorname{op}} \rightarrow \dercat(X) \qquad \mathcal{F} \mapsto \operatorname{RHom}(\mathcal{F}, \mathcal{O}_X)
\end{equation}
which also restricts to perfect complexes. We denote as 
\[
    \univC^\vee = \operatorname{Hom}(\univC,\mathcal{O}_X)
\]
the dual taken in the category of coherent sheaves. \newline

\noindent \textbf{Gerbes. }Let $\mathcal{X} \rightarrow X$ be a $\BG_m$--gerbe. We have a weight decomposition
\[
    \dercat(\mathcal{X}) = \bigoplus_{\chi \in \BZ} \dercat(\mathcal{X})_{\chi}
\]
where $\dercat(\mathcal{X})_{\chi}$ is the subcategory of objects such that the scalar $\BG_m$ action has weight $\chi$. In particular, the duality functor \eqref{eqn : notation duality} changes the sign of the weight, both with respect to bounded complexes and perfect complexes. \newline

\noindent\textbf{K--theory. }We denote the K--theory of $X$ as $K(X)$.

\section{Setup and review}

Let $S$ be a smooth projective surface. In this Section we recall the definitions of certain moduli spaces of stable sheaves on $S$, together with a Fourier--Mukai autoequivalence.

\subsection{Compactified Jacobians of integral curves}\label{subsec : compactified pic int curv}
    
We start by considering an integral curve $X$ of arithmetic genus $g$ with locally planar singularities. We recall the definition of compactified Picard stack of $X$ and by recalling its Fourier -- Mukai autoequivalence, following \cite{melo2017fouriermukaiautodualitycompactifiedjacobians} and \cite{toda2026proofdolbeaultgeometriclanglands} .
  \begin{definition}\label{def : rk one torsion--free sheaf}
       A coherent sheaf $L$ on $X$ is called
       \begin{itemize}
           \item \textit{rank--1} if the rank of the fiber of $L$ at the generic point is 1
           \item \textit{Pure} if for any nonzero subsheaf $L'\subset L$, the support of $L'$ coincides with the support of $L$
           \item \textit{Torsion--free} if it is pure and the support of $L$ is $X$.
       \end{itemize}
       Moreover, we denote the \textit{degree} of $L$ by $
        \operatorname{deg} L = \chi(L) - \chi(\mathcal{O}_X) $.
   \end{definition}

   \noindent The functor
\[
    \overline{\mathcal{J}_X}(d) \colon \operatorname{(Aff)^{op}} \longrightarrow \operatorname{Groupoids}
\]
sending an affine scheme $T$ to the groupoid of flat families of coherent sheaves on $X \times T \rightarrow T$ that are fiberwise rank--1, degree $d$ and torsion--free is a $\BG_m$ gerbe over its fine moduli space
\begin{equation}\label{eqn : gm gerbe for a curve}
    \overline{\mathcal{J}_X}(d) \longrightarrow \overline{J_X}(d) 
\end{equation}
In particular, there exists a universal object $\mathcal{F}^X$ on $X \times \overline{J_X}(d)$, which makes \eqref{eqn : gm gerbe for a curve} into a trivial gerbe. The scheme $\overline{J_X}(d) $ is proper, irreducible and lci \cite{melo2015finecompactifiedjacobiansreduced} and of dimension $g$, and contains the Picard scheme of degree $d$ line bundles on $X$ as an open dense subset, hence we refer to it as a \textit{fine compactified Picard scheme} for the curve $X$. \newline

\hspace{1 cm}

\noindent The aforementioned gerbe structure induces a decomposition 
\[
    \dercat({\overline{\mathcal{J}_X}(d)}) = \bigoplus _{\chi \in \BZ} \dercat({\overline{\mathcal{J}_X}(d))_ \chi}
\]
into isotypic components. The work of Arinkin \cite{arinkin2010autodualitycompactifiedjacobianscurves} allows us to define a sheaf
\[
    \mathcal{P}^X_{d,e} \in \operatorname{Coh}(\overline{\mathcal{J}_X}(d) \times \overline{\mathcal{J}_X}(e)) 
\]
of bi--weight $(e +g -1,d+g-1)$ as the maximal Cohen--Macaulay extension of the Poincaré sheaf.

\begin{proposition}[Theorem A in \cite{melo2017fouriermukaiautodualitycompactifiedjacobians}]
The Fourier--Mukai transform of kernel $ \mathcal{P}^X_{d,e}$ induces an equivalence of categories
\[
    \Phi_{ \mathcal{P}^X_{d,e}} \colon \dercat({\overline{\mathcal{J}_X}(d))_{ -e -g+1}} \longrightarrow \dercat({\overline{\mathcal{J}_X}(e))_{ d+g-1}}
\]
Moreover, the inverse of $\Phi_{ \mathcal{P}^X_{d,e}} $ is a Fourier--Mukai transform whose kernel is $\mathbb{D}( \mathcal{P}^X_{d,e})[g] $. The same holds on perfect complexes.
\end{proposition}

\subsection{Relative compactified Jacobians of families of curves on surfaces}\label{subsec : relative compactified jacobians}
We are interested in a relative version of the constructions of the previous Subsection. We consider a flat family of integral curves on $S$ which we denote as
    \begin{equation}\label{eqn : family of curves}
    \begin{tikzcd}
	{\mathcal{C}} & S \\
	B
	\arrow["{\operatorname{ev}}", from=1-1, to=1-2]
	\arrow["f", from=1-1, to=2-1]
    \end{tikzcd}
    \end{equation}
where we assume the base $B$ to be smooth and $\operatorname{ev} \colon \mathcal{C} \rightarrow S$ is the natural evaluation map. We let
   \[
        \mD \colon (\operatorname{Aff}/B)^{\operatorname{op}} \longrightarrow \operatorname{Groupoids}
   \]
  to be the functor defined as follows. For a $B$--scheme $T$, we set $\mathcal{C}_T =\mathcal{C} \times_B T$. Then $\mD(T)$ is the groupoid of coherent sheaves $L_T$ on $\mathcal{C}_T$, flat over $T$, such that for any closed point $t \in T$, the pullback $L_t$ is a rank--1 torsion--free sheaf on $\mathcal{C}_t$ of degree $d$. Such functor is representable by a stack, which we refer to as the \textit{relative compactified Picard stack} of the family $\mathcal{C}/B$. The closed points of the stack $\mD$ are then given by pure 1--dimensional sheaves on $S$ of the form $\iota_{*}L$, where $\iota \colon X \hookrightarrow S$ denotes the embedding of a curve $X$ lying in the family and $L$ is a rank--1 torsion--free sheaf on $X$. We denote as $c_1$ the first Chern class of these sheaves. In order to lighten the notation, we henceforth suppress the embedding $\iota$, and we always understand the closed points of $\mD$ as coherent sheaves on $S$. Let $H$ be a generic polarization on $S$.
  
  \begin{definition}\label{def : Hss sheaves on S}
       A pure one dimansional sheaf $F$ on the polarized surface $(S,H)$ is \textit{Gieseker H--(semi)stable} if for all proper pure one dimensional quotients $F\twoheadrightarrow E$ we have
       \[
            \frac{\chi(E)}{H \cdot c_1(E)} > (\geq)  \frac{\chi(F)}{H \cdot c_1(F)}
       \]
  \end{definition}

   \noindent It is immediate from the definition that if $F$ is the pushforward of a rank $1$ tosion free sheaf on an integral curve, then it is stable. This yields an isomorphism of stacks
    \[
        \mD \cong \mathcal{M}_H(0,c_1,c_2)|_B
    \]
   where the right hand side denotes the moduli stack of $H$--stable sheaves on $S$ of rank $0$, first Chern class $c_1$ and second Chern class $c_2$, base changed along the family \eqref{eqn : family of curves} via the Fitting support map. Here the integer $c_2$ is a function of $d$ via the Grothendieck--Riemann--Roch Theorem -- see \cite{MR4510173}, Section 2. 
    
    \hspace{1cm}

   \noindent \textbf{Good moduli space. }There is a good moduli space map
    \[
         \mathcal{M}_d \rightarrow M_d
    \]
    which is a $\BG_m$--gerbe. The fiber of the support map $M_d \rightarrow B$ coincide with the the compactified Picard schemes of the previous subsection. In particular 
    \begin{itemize}
        \item The support map is flat, proper, with lci and irreducible fibers, i.e. it is synthomic -- see Theorem 9 in \cite{1360011144591746304}. This implies that $M_d$ itself is lci, and the same holds for $\mD$.
        \item $M_d$ is a $g + \operatorname{dim} B$ dimensional variety, and the dimension of $\mD$ is $\dim B + g -1$.
    \end{itemize}
     Under suitable ampleness hypothesis on the family $\mathcal{C}/B$, one can actually show that $M_d$ is smooth -- See CorollaryB2 in \cite{fantechi1997eulernumbercompactifiedjacobian}. 

    \hspace{1 cm}

     \noindent \textbf{Universal sheaves.} Let $\univS_d$ be the universal sheaf on $\mD\times S$. If there is no risk of confusion, we leave implicit the subscript $d$ from the notation. Thanks to the above discussion, we can see $\univS$ as a family of sheaves on $S$, which is flat over $\mD$. As a consequence, the sheaf $\univS$ inherits some properties of the sheaves it parametraises. For example, a pure one dimensional sheaf with integral support is Cohen--Macaulay on $S$, hence it has projective dimension $1$ by the Auslander–Buchsbaum formula.
     
     \begin{proposition}\label{prop : two step resolution}
          There exists a universal torsion sheaf  $\univS \in \operatorname{Coh}(\mD \times S)$ with a two step resolution by vector bundles 
    \begin{equation}\label{eqn : two step resolution}
        0 \rightarrow \mathcal{W} \rightarrow \mathcal{V} \rightarrow \univS \rightarrow 0
    \end{equation}
     \end{proposition}

    \begin{proof}
        The proof is the same as that of Proposition 2.2 in \cite{neguţ2021shufflealgebrasassociatedsurfaces}, but we include it for completeness. Let $p_1 \colon \mD \times S \rightarrow \mD$ and $p_2 \colon \mD \times S \rightarrow S$ be the natural projections. Thanks to Grauert's Theorem we can find an integer $m >>0$ such that
        \[
            Rp_{1*}(\univS \otimes p_1^*\mathcal{O}(mH)) = p_{1*}(\univS \otimes p_1^*\mathcal{O}(mH)) 
        \]
        is a locally free sheaf on $\mD$. Moreover, the adjunction map
        \[
             p^*_1 \left[p_{1*}(\univS \otimes p_1^*\mathcal{O}(mH)) \right] \otimes \mathcal{O}(-mH) \rightarrow\mathcal{U}_d
        \]
        is surjective. We then set 
        \[
            \mathcal{V} =  p^*_1 \left[p_{1*}(\univS \otimes p_1^*\mathcal{O}(mH)) \right]\otimes \mathcal{O}(-mH)   \quad \text{and} \quad \mathcal{W} =\operatorname{Ker}(\operatorname{ev})
        \]
        Base change via any closed point $\{L\} \times S \hookrightarrow \mD \times S$ yields a short exact sequence
        \[
            0 \rightarrow \mathcal{W}|_{\{L\} \times S } \rightarrow  \mathcal{V}|_{\{L\} \times S } = H^0(S,L\otimes \mathcal{O}(mH)) \rightarrow L \rightarrow 0
        \]
        Since $ \mathcal{V}|_{\{L\} \times S } $ is a vector bundle and $L$ has projective dimension $1$, we see that $ \mathcal{W}|_{\{L\} \times S } $ is locally free. The fiberwise criterion for local freeness then implies that $\mathcal{W}$ is locally free on $\mD \times S$.
    \end{proof}

    \noindent Consider the closed embedding
     \begin{equation}\label{eqn : univC pushes forward to univS}
        \operatorname{id \times ev} \colon \mD\times_B \mathcal{C} \hookrightarrow \mD\times S
    \end{equation}
    induced by the family \eqref{eqn : family of curves}. We denote as $\qtilde $ the canonical sheaf of $\mD\times_B \mathcal{C}$. 

    \begin{lemma}\label{lem : q1q2q3 relation}
        The ideal sheaf of the embedding \eqref{eqn : univC pushes forward to univS} is $(\det \univS)^\vee \in \operatorname{Pic}(\mD \times S)$. Moreover, we have an equality of line bundles
        \[
            (\operatorname{id \times ev})^*(\det \univS \boxtimes \omega_S) = \qtilde
        \]
    \end{lemma}
    \begin{proof}
        In order to prove the first assertion we give an argument on closed points. Nemely, $L$ be a closed point in $\mD$, and denote as $X\subset S$ its support. Then we have a locally free resolution on $S$
        \[
            0 \rightarrow W \xrightarrow{\phi} V \rightarrow L \rightarrow 0
        \]
        Then taking the determinant yields a well defined section
        \begin{equation}\label{eqn : fitting ideal}
            \frac{\det {W}}{\det {V}} \xrightarrow{\det(\phi)} \mathcal{O}_{ S} 
        \end{equation}
        This section cuts out the zeroth Fitting divisor of the sheaf $L$ in $\mD \times S$, and we see that this is a Cartier divisor in $S$. In particular, such Fitting ideal identifies with the ideal sheaf of the support $\mathcal{O}_S(-X)$. The above argument can be extended in families, and the claim follows. The second claim then follows from the first one by adjunction.
    \end{proof}

     \noindent A universal sheaf $\univC_d \in \operatorname{Coh}(\mD \times_B \mathcal{C})$ is defined. Again, we will omit the subscript $d$ in order to lighten the notation. As opposed to the case of a single curve, the sheaf $\univC$ does not admit a two step resolution, because a torsion--free sheaf $L$ on a singular curve $X$ can have infinite projective dimension at singular points. On the other hand, we have the following tautological property.

     \begin{proposition}\label{prop : different universal objects}
        There is an identification of sheaves on $\mD \times S$
    \[
        (\operatorname{id \times ev}) _*\univC = \univS
    \]
     \end{proposition}

     \noindent In the following, we will also consider the sheaf
     \begin{equation}\label{eqn : u-}
         \univS^- = (\operatorname{id \times ev})_*\univC^\vee
     \end{equation}
     where the dual is intended in the category of sheaves.

    \hspace{1 cm}

   \noindent  \textbf{Poincaré--Arinkin sheaf.} Since the good moduli space map $\mD \rightarrow M_d$ is a $\BG_m$--gerbe, we have a decomposition into isotypic components
     \[
        \dercat({\mD}) = \bigoplus_{\chi \in \BZ} \dercat({\mD})_\chi
     \]
     In a similar fashion as in the case of a single curve, we can define a relative Arinkin sheaf
     \[
        \poincareDE \in \operatorname{ Coh}(\mD \times_B \mE)_{(e,d)}
     \]
     of bi--weight $(e,d)$. For future reference, we explain the construction more explicitly. Denote by $\mD^{sm}$ the locus of line bundles. If $L'= \mathcal{O}(\sum a_ix_i) \in \mEsmootht$ is locally free and $L\in \mD$ are sheaves on the same spectral curve, we set
    \[
        \poincareDE|_{(L,L')}= \bigotimes_i L_{x_i}^{\otimes a_i}
    \]
    Here, if $a<0$ we set $L^{\otimes a} = (L^\vee)^{-a}$. This can be expressed more precisely in terms of universal sheaves. Let $p_{ij}$ denote the projections from $\mE \times_B \mathcal{C} \times_B \mD$. Then the expression
    \begin{equation}\label{eqn : expression of poincare}
        \poincareDE = \det(p_{13*}(p_{12}^*\univC_e \otimes p_{23}^*\univC_d)) \otimes \det(p_{13*}\mathcal{O})\otimes \det(p_{13*}p_{12}^*\univC_e)^\vee\otimes \det(p_{13*}p_{23}^*\univC_d)^\vee
    \end{equation}
    holds on the open $\mEsmootht \times_B \mD \cup \mE \times_B\mDsmooth$. The sheaf $\poincareDE$ is then defined by taking the maximal Cohen--Macaulay extension over the whole space, and it induces the quarter turn equivalence as follows.

    \begin{proposition}[Proposition 2.28 in \cite{toda2026proofdolbeaultgeometriclanglands}]\label{prop : prop 2.28 in toda}
        The Fourier--Mukai transform induced by $\poincareDE$ 
        \begin{equation}\label{eqn : fourier mukai def}
            \Phi_{d,e} \colon \dercat(\mD)_{ -e} \longrightarrow \dercat(\mE)_{d}
        \end{equation}
        is an equivalence. Moreover, the inverse of $\Phi_{d,e}$ is given by the kernel object $\mathbb{D}(\poincareED) \otimes p^*_1\omega_{M_d/B}[g]$. The same holds on perfect complexes.
    \end{proposition}

    \begin{remark}\label{rmk : open locus}
    Any open subset $B' \subset B$ determines an open substack $\mD ' \subset \mD$, with a compatible restriction of the universal sheaves. Consequently, carrying out the above constructions over $B'$ is the same as considering the open substacks and subsheaves cut out by restriction to $B'$.
    \end{remark}

    \subsection{Examples}

    We list a few relevant examples.

    \hspace{1cm}
    
    \noindent \textbf{Hitchin fibration. }Let $C$ be a smooth projective curve of genus $g_0 \geq 0$ and let $D$ be a divisor on $C$. A \textit{Higgs bundle on $C$ of rank $r$ and degree $d$} is the datum of a vector bundle $E$ on $C$, and a section $\theta\in H^0(C,\operatorname{End}(E) \otimes\omega_C(D))$. Let $S = \mathbb{P}(\mathcal{O}_C \oplus \omega_C(D))$ be the compactification of the ruled surface $S^\circ =\operatorname{Tot}_C(\omega_C(D))$. The Beauville--Narasimhan--Ramanan correspondence identifies the stack $\operatorname{Higgs}_{C}(r,d)$ of rank $r$ degree $d$ Higgs bundles with a moduli stack of sheaves on $S$ \cite{Ramanan1989}. More specifically, let $\pi \colon S^\circ \rightarrow C$ be the standard projection, and let $L$ be a pure one dimensional sheaf on $S$ whose support lies in $S^\circ$. Then the correspondence sends $L$ to $E = \pi_*L$. We restrict to the \textit{elliptic locus} $\operatorname{Higgs}^{ell}_{C}(r,d)$, which is defined by the condition of the support curve in $S^\circ$ being integral. The stack $\operatorname{Higgs}^{ell}_{C}(r,d)$ is smooth. Moreover, under the aforementioned correspondence, the stack $\operatorname{Higgs}^{ell}_{C}(r,d)$ is identified with the relative compactified Picard stack of a family of curves on $S^{\circ} \subset S$. Moreover, in this setting the short exact sequence \eqref{eqn : two step resolution} can be described explicitly as follows. There exists a universal object $(\mathcal{E},\theta)$ on $\operatorname{Higgs}^{ell}_{C}(r,d) \times C$. Then, the universal torsion sheaf on $\operatorname{Higgs}^{ell}_{C}(r,d) \times S^\circ$ is the cokernel of the morphism 
    \[
        \pi^*\mathcal{E} \xrightarrow{\pi^* \Theta-\lambda\operatorname{id}} \pi^*(\mathcal{E}\otimes \omega_C(D))
    \]
    where $\lambda$ is the tautological section of $\pi^*\omega_C(D)$. This presentation can then be extended to $S$. Finally, the support map $\operatorname{Higgs}^{ell}_{C}(r,d) \rightarrow B$ is called \textit{Hitchin fibration}. If $D=0$, then this map is a Lagrangian fibration.
    
    \hspace{1cm}
    
    \noindent \textbf{The K3 case. }Let $S$ be a K3 surface. A complete linear system on $S$ associated with an ample generator of the Picard group induces a family of integral curves on $S$. In this case, the relative compactified Picard stack is smooth and the support map $M_d \rightarrow B$ is a Lagrangian fibration. This setting is related to the previous one. More specifically, one can deform the K3 surface $S$ to the projectivization of the normal cone of a curve $C \hookrightarrow S$. Along this deformation, the Lagrangian fibration associated with $S$ deforms to the Hitchin fibration above \cite{donagi1995nonlineardeformationhitchindynamical}.

    \hspace{1 cm}

    \noindent \textbf{A single curve. }We can take $B= \{\bullet\}$. In this case we are considering an integral curve $X \hookrightarrow S$, and the above constructions recover the compactified Picard stack of $X$ of the first Section, seen as a moduli stack of sheaves on $S$.

    \section{Commutation relations}
In this Section we define a family of functors on the derived category of the stacks $\m = \bigsqcup_{d}\mD$ of the previous Section.

\subsection{Correspondences}\label{subsec : correspondences}

We define stacks of Hecke modifications in our setting. Compare with Definition 2.16 in \cite{neguţ2022heckecorrespondencessmoothmoduli}.

\begin{definition}\label{def : Hecke correspondences}
    For a set partition $\lambda$ of size $n$ we set
    \[
        \z_{\lambda} \colon  (\operatorname{Aff}/B)^{\operatorname{op}} \longrightarrow \operatorname{Groupoids}
    \]
    to be the functor defined as follows. For a $B$--scheme $T$, we set $\mathcal{C}_T =T \times_B \mathcal{C} \xhookrightarrow{j_T} T\times S$. Then $\z_\lambda(T)$ is the groupoid of flags of coherent sheaves $L_0 \subset \dots \subset L_n$ on $\mathcal{C}_T $, flat over $T$, endowed with the following data.
    \begin{enumerate}
        \item For any closed point $t \in T$ the fiber $L_{i,t}$ is a rank $1$ torsion--free sheaf on $\mathcal{C}_t$. We set $d_i = d_0 +i$ to be the fiberwise degree of $L_i$.
        \item\label{itm : xi} There are sections $\sigma_1, \dots, \sigma_n \colon T \rightarrow \mathcal{C}_T$ such that $\sigma_i = \sigma_j$ if $i \simeq j$ in $\lambda$. We set $x_i$ to be the composition $T \xrightarrow{\sigma_i} \mathcal{C}_T \xhookrightarrow{j_T} T \times S$
        \item\label{itm : def of Li} There are line bundles $\linebundle_1, \dots, \linebundle_n$ on $T$ such that $j_{T*}(L_i/L_{i-1}) = \Gamma_*^{i}(\linebundle_i)$, where $\Gamma^i \colon T \hookrightarrow T \times S$ is the graph of the composition $x_i$.
    \end{enumerate}
    Finally, we set
    \[
        \z_n^\bullet = \z_{(1,\dots,1)}
    \]
    \end{definition}
    \noindent We first explain the notation. The functor $\z_\lambda$ is represented by a stack and we denote by $L_0\subset _{x_1} L_1 \dots \subset_{x_n} L_n$ its closed points, where the notation $L' \subset_{x} L $ means that the sheaves $L,L'$ lie in a short exact sequence 
    \[
        0 \rightarrow L' \rightarrow L \rightarrow \BC_x \rightarrow 0
    \]
    as sheaves on $S$. As in the above Definition, we let $d_i$ be the degree of the $i$th sheaf of the flag $L_0\subset _{x_1} L_1 \dots \subset_{x_n} L_n$. Thus we have natural maps $p_i \colon \z_{\lambda} \rightarrow \mathcal{M}_{d_i}$ which only remembers the sheaf $L_i$ in the flag. Let $\univS_{i} \in \operatorname{Coh}(\z_\lambda \times S)$ be the pullback of the universal sheaf on $\mathcal{M}_{d_i} \times S$ along the map $p_i \times \operatorname{id}_{S}$. We have natural short exact sequences
\begin{equation}\label{eqn : taut sequence for univ on z}
    0 \rightarrow \mathcal{W}_i \rightarrow \mathcal{V}_i \rightarrow \univS_{i} \rightarrow 0
\end{equation}
on $\z_{\lambda} \times S$, for $i= 0,\dots,n$. More precisely, despite the maps $p_i$ are not flat, the sequence \eqref{eqn : taut sequence for univ on z} is exact because all three terms are flat over $\mD$. Moreover, we denote as $\linebundle_1, \dots, \linebundle_n$ the tautological line bundles on $\z_\lambda$ defined by \ref{itm : def of Li}. It follows from the definitions the aforementioned universal sheaves fit into an exact sequence
 \begin{equation}\label{eqn : tautological sequence for Li}
        0 \rightarrow \mathcal{U}_{{i-1}} \rightarrow \univS_{i} \rightarrow \Gamma^{x_i}_*\linebundle_i \rightarrow 0
    \end{equation}
    on $\z_\lambda \times S$. Finally, we have forgetful morphisms
\[
    \begin{tikzcd}
	& {\z_{\lambda}} & \\
	{\z_{\lambda|}} & S & {\z_{| \lambda}}
	\arrow["{p_+}"', from=1-2, to=2-1]
	\arrow["{p_{S,i}}", from=1-2, to=2-2]
	\arrow["{p_-}", from=1-2, to=2-3]
\end{tikzcd}
\]
Similarly to Proposition 2.19 in \cite{neguţ2022heckecorrespondencessmoothmoduli}, the maps $p_{\pm} \times p_S$ can be understood as projectivization of the universal sheaves in \eqref{eqn : taut sequence for univ on z} -- See also Alternatively, this is shown in Section 8 of \cite{jiangcpxs} for a more general treatment in a rank--0 setting --. This makes all the $\z_{\lambda}$'s into $\BG_m$ gerbes over (possibly singular) schemes. We now describe these features explicitly for the relevant cases.

\hspace{1 cm}

\noindent \textbf{Geometry of $\z_1. $ }We describe the geometry of the one step Hecke modifications. 

\begin{proposition}
\begin{enumerate}
    \item The morphism 
        \[
    \pi_- \times \pi_S \colon \z_1 \rightarrow \mathcal{M}_{d_1} \times S \qquad (L_0 \subset_x L_1) \mapsto (L_1,x)
    \]
    can be realised as the diagonal arrow in 
    \[\begin{tikzcd}
	{\z_1} & {\BP_{\mathcal{M}_{d_1} \times S}(\mathcal{V}_1)} \\
	& {\mathcal{M}_{d_1} \times S}
	\arrow["\iota", hook, from=1-1, to=1-2]
	\arrow["{\pi_- \times \pi_S }"', from=1-1, to=2-2]
	\arrow["\rho", from=1-2, to=2-2]
\end{tikzcd}\]
where the horizontal map is the inclusion cut out by the vanishing of the section
\begin{equation}\label{eqn : section - z1}
    \rho^*(\mathcal{W}_1) \rightarrow \rho^*(\mathcal{V}_1) \xrightarrow{\operatorname{taut}} \mathcal{O}(1)
\end{equation}
    
    In other words, the map $\pi_- \times \pi_S$ coincides with the projectivization of the universal sheaf $\univS_{d_1}$.

\item The morphism 
     \[
    \pi_+ \times \pi_S \colon \z_1 \rightarrow \m_{d_0} \times S \qquad (L_0 \subset_x L_1) \mapsto (L_0,x)
    \]
     can be realised as the diagonal arrow in 
    \[\begin{tikzcd}
	{\z_1} & {\BP_{\mathcal{M}_{d_0} \times S}(\mathcal{W}_0^\vee \otimes \omega_S)} \\
	& {\mathcal{M}_{d_0} \times S}
	\arrow["\iota", hook, from=1-1, to=1-2]
	\arrow["{\pi_+ \times \pi_S}"', from=1-1, to=2-2]
	\arrow["\rho", from=1-2, to=2-2]
\end{tikzcd}\]
where the horizontal map is the inclusion cut out by the vanishing of the section
\begin{equation}\label{eqn : section + z1}
    \rho^*(\mathcal{V}_0^\vee \otimes \omega_S) \rightarrow \rho^*(\mathcal{W}_0^\vee \otimes \omega_S) \xrightarrow{\operatorname{taut}} \mathcal{O}(1)
\end{equation}
In other words, the map $\pi_+ \times \pi_S$ coincides with the projectivization of the universal sheaf $\univS_{d_0}^\vee [1] \otimes \omega_S$.
\end{enumerate}
\end{proposition}
\begin{proof}
    This can be shown as in Proposition 2.19 in \cite{neguţ2022heckecorrespondencessmoothmoduli}. More specifically, one can see that the $T$--points of the derived zero loci of the sections \eqref{eqn : section - z1} and \eqref{eqn : section + z1} coincide with the $T$--points of $\z_1$ according to Definition \ref{def : Hecke correspondences}.
\end{proof}

\noindent Let $r$ be the rank of the vector bundle $\mathcal{V}$ on $\mD \times S$ from Proposition \ref{prop : two step resolution}. Since $\mD$ is lci, the projectivization $\BP_{\mD \times S}(\mathcal{V})$ is lci and hence Cohen--Macaulay. In particular, thanks to the above Proposition we can realise the correspondence $\z_1$ as the derived zero locus of $r$ regular functions in the a Cohen--Macaulay ambient space. It follows that $\z_1$ has expected dimension
\[
    \operatorname{expdim}\z_1 =\dim (\mD \times S) -1 = \dim B + g . 
\]

\begin{proposition}\label{prop : z1}
    The correspondence $\z_{1}$ is a classical stack, lci, irreducible and of dimension $ \dim B + g$. Moreover, the support map 
    \[
        \z_{1} \rightarrow B
    \]
    is flat.
\end{proposition}
\begin{proof}
    The dimension computation, irreducibility and the flatness are shown in \cite{groechenig2018moduliflatconnectionspositive}. Thanks to the above discussion we therefore conclude that the dimension of $\z_1$ matches its expected dimension. In turn, this implies that $\z_1$ is classical and lci.
\end{proof}

\hspace{1 cm}

\noindent \textbf{Geometry of the correspondence $\z^\bullet_2$. }We describe the geometry of the two step Hecke correspondence.

\begin{proposition}
\begin{enumerate}
    \item\label{itm : 1 in der proj for z2} The morphism 
    \[
        p_{+} \colon \z_2^\bullet \rightarrow \z_1 \qquad (L_0\subset _x L_1 \subset_x L_2) \mapsto (L_1 \subset_x L_2)
    \]
    can be realised as the diagonal arrow in the diagram 
    \[\begin{tikzcd}
	{\z^\bullet_2} & {\BP_{\z_1}(\Gamma^{*}\mathcal{V}_1)} \\
	& {\z_1}
	\arrow["\iota", hook, from=1-1, to=1-2]
	\arrow["{p_+ }"', from=1-1, to=2-2]
	\arrow["\rho", from=1-2, to=2-2]
\end{tikzcd}\]
where the horiziontal arrow is the inclusion cut out by the vanishing of the section
\begin{equation}\label{eqn : section + xx}
    \rho^*(\Gamma^{*}(\mathcal{W}_1))\rightarrow \rho^*(\Gamma^{*}(\mathcal{V}_1))\xrightarrow{\operatorname{taut}} \mathcal{O}(1)
\end{equation}

\item The morphism 
    \[
        p_{-} \colon \z_2^\bullet \rightarrow \z_1 \qquad (L_0\subset _x L_1 \subset_x L_2) \mapsto (L_0 \subset_x L_1)
    \]
    can be realised as the diagonal arrow in the diagram 
    \[\begin{tikzcd}
	{\z^\bullet_2} & {\BP_{\z_1}(\Gamma^{*}(\mathcal{W}^\vee_1 \otimes\omega_S))} \\
	& {\z_1}
	\arrow["\iota", hook, from=1-1, to=1-2]
	\arrow["{p_- }"', from=1-1, to=2-2]
	\arrow["\rho", from=1-2, to=2-2]
\end{tikzcd}\]
where the horiziontal arrow is the inclusion cut out by the vanishing of the section
\begin{equation}\label{eqn : section - xx}
    \rho^*(\Gamma^{*}(\mathcal{V}_1^\vee \otimes \omega_S))\rightarrow \rho^*(\Gamma^{*}(\mathcal{W}_1^\vee \otimes \omega_S))\xrightarrow{\operatorname{taut}} \mathcal{O}(1)
\end{equation}
\end{enumerate}
\end{proposition}

\begin{proof}
    Again, this can be shown by using the functor of points description as in Proposition 2.19 in \cite{neguţ2022heckecorrespondencessmoothmoduli}. 
\end{proof}

\noindent The above Proposition allows us to carry out a similar analysis as that for $\z_1$. Retaining the notation from item \ref{itm : 1 in der proj for z2} in the above Proposition, we can realise the correspondence $\z_2^\bullet$ as the derived zero locus of $r' = \operatorname{rank}\Gamma^*\mathcal{V}_1$ regular functions on the lci ambient space $\BP_{\z_1}(\Gamma^*\mathcal{V}_1)$. However, we can see that one of these equations is redundant, i.e. the section \eqref{eqn : section + xx} is not regular. 

\begin{lemma}
We have the following on $\z_1 = \{(L_0 \subset_x L_1)\}$.
    \begin{enumerate}
        \item There is an injective map of sheaves $\linebundle_1 \otimes p_S^* \omega_S \hookrightarrow \Gamma^*\mathcal{W}_1$ with locally free quotient, such that the composition
        \begin{equation}
            \linebundle_1 \otimes p_S^* \omega_S \hookrightarrow \Gamma^*\mathcal{W}_0 \rightarrow \Gamma^*\mathcal{V}_0
        \end{equation}
        vanishes.

        \item There is an injective map of sheaves $\linebundle_1^{-1}  \hookrightarrow \Gamma^*\mathcal{V}_1^\vee$ with locally free quotient, such that the composition
        \begin{equation}
            \linebundle_1^{-1}  \hookrightarrow (\Gamma^*\mathcal{V}_1)^\vee \rightarrow (\Gamma^*\mathcal{W}_1)^\vee
        \end{equation}
        vanishes.
    \end{enumerate}
\end{lemma}
\begin{proof}
    The lemma can be shown as in Proposition 2.21 in \cite{neguţ2022heckecorrespondencessmoothmoduli}.
\end{proof}

\noindent In particular, the section \eqref{eqn : section + xx} factors through 
\begin{equation}\label{eqn : secion without redundancy}
    \frac{\Gamma^*\mathcal{W}_1}{\linebundle_1 \otimes p_S^*\omega_S} \rightarrow \mathcal{O}(1) \quad 
\end{equation}
where $\frac{\Gamma^*\mathcal{W}_1}{\linebundle_1 \otimes p_S^*\omega_S}$ is a locally free sheaf of rank $r' -1$. We conclude from this that $\z_2^\bullet$ has expected dimension
\[
    \operatorname{expdim}(\z_2^\bullet) =\dim (\z_1)  =  \dim B + g \ . 
\]

\begin{proposition}\label{prop : z2}
    Assume that one of the following hypothesis is satisfied by the family $\mathcal{C}/B$.
    \begin{enumerate}
        \item\label{itm : hp nodal curves} All curves have at worst nodal singularities.
        \item\label{itm : hp jets} The family $\mathcal{C}/B$ comes from a linear system which separates $m$--jets at all points of $S$
    \end{enumerate}
    Then $\z_{2}^\bullet$ is a classical stack of expected dimension $ \dim B + g$ and lci.
\end{proposition}
\begin{proof}
    In light of the above discussion, we can proceed as in the proof of Proposition \ref{prop : z1}. Namely it is enough to show that the classical dimension of $\z_2^\bullet$ matches its expected dimension. \newline 
    
   \noindent Let us assume that hypothesis \ref{itm : hp nodal curves} holds. Then we can see that the fibers of the map 
        \begin{equation}\label{eqn : forgetful map in proof of z2}
            \z_2^\bullet \rightarrow \mathcal{M}_{d_2} \times S \qquad (L_0 \subset_x L_1 \subset_x L_2) \mapsto (L_2,x)
        \end{equation}
        have dimension either $1$ or $0$. In fact, the positive dimensional fibers only occur at the locus where $x$ is a nodal point in the support of $L_2$. In this case the set of isomorphism classes of subsheaves $(L_1 \subset _x L_2)$ are identified identified with 
    \[
        \BP(\operatorname{Hom}_X(L_2|_x , \BC_x))
    \]
    Writing the local model for the sheaf $L_2$ at $x$ yields the following two possibilities.
    \begin{enumerate}
        \item If $L_2$ is locally free at $x$ then the fiber $L_2|_x$ is one dimensional. Hence there is only one choice for $L_1$ which is not locally free at $x$
        \item If $L_2$ is not locally free at $x$ then the fiber $L_2|_x$ has dimension $2$. In this case the possible isomorphism classes for $L_1$ vary in $\BP^1$, and they are generically locally free at $x$.
    \end{enumerate}
    Repeating the analysis for the further inclusion $L_0 \subset_x L_1$ proves our claim. Finally, observe that the locus where $x$ is nodal has codimension greater than $1$ in $\mD \times S$. We thus conclude that the fibers of the forgetful map \eqref{eqn : forgetful map in proof of z2} have dimension 1 on a high--codiemensional locus of $\z_1$, which concludes the proof.\newline

    \noindent Assume that hypothesis \ref{itm : hp jets} holds. We show that the classical fibers of the map
    \begin{equation}\label{eqn : forgetful map from 2 to 1}
        \z_{2}^\bullet \longrightarrow \z_{1} \qquad (L_0 \subset_x L_1 \subset_x L_2) \mapsto (L_1 \subset_x L_2)
    \end{equation}
    have dimension $i$ only over a subvariety of $\z_1$ of codimension at least $i$. Namely for a scheme $X$ and a point $x\in X$ let $\operatorname{mult}_{X}(x)$ denote the multiplicity, and consider the locus 
    \[
        D_i = \{ b \in B \  | \ \text{the curve } \mathcal{C}_b \text{ contains a point }x \text{ such that } \operatorname{mult}_{\mathcal{C}_b}(x) > i \}
    \]
    In local coordinates, the condition $\operatorname{mult}_{\mathcal{C}_b}(x) > i$ means that the curve $\mathcal{C}_b$ is cut out near $x$ by an equation $f$ whose derivatives vanish up to order $i$. Our hypothesis \ref{itm : hp jets} can be phrased by saying that 
    \begin{equation}\label{eqn : hypothesis jets explained}
        \operatorname{codim}_B D_i \geq i
    \end{equation}
    By \eqref{eqn : hypothesis jets explained} and by flatness of the support map $\z_1 \rightarrow B$, we deduce that the corresponding locus
    \begin{equation}\label{eqn : di in zi}
        \{ (L_1 \subset_x L_2) \in \z_1 \  | \ \text{the support of } L_1,L_2 \text{ contains a point }x \text{ of multiplicity }  > i \}
    \end{equation}
    has codimension at least $i$ in $\z_{1}$. Let $\mu_x(L)$ denote the maximal number of generators for the stalk of a rank--1 torsion--free sheaf $L$ at $x$. We have a general inequality \cite{Yhee_2023}
     \[
        \dim (L|_x) =\mu_x(L) \leq \operatorname{mult}_{\mathcal{C}_b}(x) 
     \]
     where the first equality comes from Nakayama's Lemma. Finally, the fiber of the map \eqref{eqn : forgetful map from 2 to 1} at a point $(L_1\subset _x L_2)$ is the projectivization of $\BP(L_1|_x)$. In particular, such fiber can attain dimension $i$ only on the locus \eqref{eqn : di in zi}. Thus the above codimension analysis ends the proof.
\end{proof}

\noindent In the following, we consider $\z_2^\bullet$ as a classical stack if the hypothesis of Proposition \ref{prop : z2} are satisfied. Otherwise, we take $\z_2^\bullet$ with the derived structure induced by its presentation as the derived zero locus of \eqref{eqn : secion without redundancy}. The upshot of the constructions of this Subsection is the following.

\begin{corollary}\label{cor : proper and lci}
    Under the hypotesis or this Section, the maps
    \[
        \pi_\pm \times \pi_S \colon \z_1 \longrightarrow \mD \times S \quad \text{and} \quad p_\pm \colon \z_2^\bullet \longrightarrow \z_1
    \]
    are proper and lci.
\end{corollary}

\begin{remark}\label{rmk : curve vs surface}
    The remarkable feature of the above Corollaryis that it covers the case in which the starting family $\mathcal{C/B}$ is just a integral curve $X\subset S$. The reason is that we are setting up the Definition \ref{def : Hecke correspondences} in the ambient \textit{smooth} surface $S$. Indeed, consider the naive Hecke correspondence
    \[
        \z_1^X = \{ 0 \rightarrow L_0 \rightarrow L_1 \rightarrow \BC_x \rightarrow 0\ | \ \text{short exact sequence in } X , \ x\in X\}
    \]
    In this case, one could consider the universal sheaf $\univC^X$ on $\overline{\mathcal{J}_X}(d) \times X$ and show that $\z_1^X = \BP_{\overline{\mathcal{J}_X}(d) \times X}(\univC^X)$. However, the sheaf $\univC^X$ has infinite homological dimension, so the projection 
    
    $$ \pi_-^X\colon \z_1^X  \rightarrow \mathcal{J}_X(d) \times X$$
    
    \noindent will fail to be lci. More explicitly, let $L_1$ be a rank--1 torsion--free sheaf on $X$, and let $x \in X$. Then the relative cotangent complex of $\pi_-^X$ at the point $(L_1,x)$ is
    \begin{equation}\label{eqn : bad fiber}
        \operatorname{cofib} \Big(\BC \rightarrow\operatorname{RHom}_X(L_1,\BC_x)\Big)
    \end{equation}
   This follows from Theorem 4.27 in \cite{jiangcpxs}. If $x$ is a singular point in $X$ and $L_1$ is not locally free at $x$, then the above complex is infinite. This shows that the relative cotangent complex of the map $\pi_-^X$ will not be bounded either. In our setting we overcome this problem by considering $L_1$ and $\BC_x$ as sheaves on the surface $S$. Then, $\BC_x$ is the structure sheaf of a smooth point and $L_1$ is a Cohen--Macaulay sheaf in codimension $1$, hence it has homological dimension $1$.
\end{remark}

\subsection{Commutation relations: statement}
\noindent Consider the diagram 
\begin{equation}\label{eqn : zig zag}
\begin{tikzcd}
	&& {\z_2^\bullet} && {\z_2^\bullet} & \cdots & {\z_2^\bullet} && \\
	& {\z_1} && {\z_1} &&&& {\z_1} \\
	\mD &&&&&&&& {\mathcal{M}_{d+n} \times S}
	\arrow["{p_+}"', from=1-3, to=2-2]
	\arrow["{p_-}", from=1-3, to=2-4]
	\arrow["{p_+}"', from=1-5, to=2-4]
	\arrow["{p_-}", from=1-7, to=2-8]
	\arrow["{\pi_+}"', from=2-2, to=3-1]
	\arrow["{\pi_- \times \pi_S}", from=2-8, to=3-9]
\end{tikzcd}
\end{equation}

\noindent Under the hypothesis of Proposition \ref{prop : z2}, we can consider \eqref{eqn : zig zag} to be a diagram of classical stacks. On the other hand, if these hypothesis do not hold we take $\z_2^\bullet$ with its derived structure of virtual dimension $\dim B +g $.Let $l_1, \dots, l_n$ be any integers. Thanks to Corollary\ref{cor : proper and lci} we define the functor ${f}_{(l_1,\dots,l_n)}$ as the composition
\[\begin{tikzcd}
	{\dercat(\z_1)} & {\dercat(\z_1)} & {\dercat(\z_1)} & \cdots & {\dercat(\z_1)} & {\dercat(\z_1)} & {\dercat(\z_1)} \\
	{ \dercat(\mD)} &&&&&& {\dercat(\m_{d+n}\times S)}
	\arrow["{\otimes \linebundle^{l_1}}", from=1-1, to=1-2]
	\arrow["{p_{-*}p_+^*}", from=1-2, to=1-3]
	\arrow["{p_{-*}p_+^*}", from=1-5, to=1-6]
	\arrow["{\otimes \linebundle^{l_n}}", from=1-6, to=1-7]
	\arrow["{(\pi_- \times \pi_S)_*}", from=1-7, to=2-7]
	\arrow["{\pi^*_+}", from=2-1, to=1-1]
\end{tikzcd}\]
followed by the renormalization $\otimes (\omega_S\otimes \operatorname{det}\univS)^{\otimes n}$. Furthermore, we define the operators ${e}_{(l_1,\dots,l_n)}$ as the composition
\[\begin{tikzcd}
	{\dercat(\z_1)} & {\dercat(\z_1)} & {\dercat(\z_1)} & \cdots & {\dercat(\z_1)} & {\dercat(\z_1)} & {\dercat(\z_1)} \\
	{ \dercat(\mD)} &&&&&& {\dercat(\m_{d-n}\times S)}
	\arrow["{\otimes \linebundle^{l_n}}", from=1-1, to=1-2]
	\arrow["{p_{+*}p_-^*}", from=1-2, to=1-3]
	\arrow["{p_{+*}p_-^*}", from=1-5, to=1-6]
	\arrow["{\otimes \linebundle^{l_1}}", from=1-6, to=1-7]
	\arrow["{(\pi_+ \times \pi_S)_*}", from=1-7, to=2-7]
	\arrow["{\pi^*_-}", from=2-1, to=1-1]
\end{tikzcd}\]
 Namely, the operators ${e}_{(l_1,\dots,l_n)}$ are defined by reversing the roles of $+$ and $-$ in the above diagram \eqref{eqn : zig zag}, and by reversing the order of the exponents $l_1, \dots, l_n$.

  \begin{remark}\label{rmk : Enk adds k to the weight} We remark a couple of features if the operators that we have just defined.
 \begin{itemize}
 
     \item Recall that under our hypothesis the stacks $\mD$ have at worst lci singularities. Thus all definitions above restrict \textit{verbatim} to perfect complexes.

      \item The operators ${f}_{(l_1,\dots,l_n)}$ and ${e}_{(l_1,\dots,l_n)}$ are defined in the case in which the family $\mathcal{C}/B$ is just an integral curve $X \subset S$. In this case we get functors
    \[
        {f}_{(l_1,\dots,l_n)} \colon \dercat({\overline{\mathcal{J}_X}(d)} )\longrightarrow  \dercat({\overline{\mathcal{J}_X}(d+n) \times S}) \qquad {e}_{(l_1,\dots,l_n)} \colon \dercat({\overline{\mathcal{J}_X}(d)} )\longrightarrow  \dercat({\overline{\mathcal{J}_X}(d-n)\times S}) 
    \]
    and analogous functors on perfect complexes.

     \item We observe that all the maps occurring in the diagram \eqref{eqn : zig zag} preserve isotypic components. On the other hand we have 
    \[
        \linebundle_1 \in \operatorname{Coh}(\z_1)_1
    \]
    It follows that the functors ${e}(l_1,\dots,l_n)$ and ${f}(l_1,\dots,l_n)$ change the isotypic component by adding $\sum l_i$ to the weight.
 \end{itemize}
\end{remark}

\noindent This paper concernes the following foundamental operators.

\begin{definition}\label{def : enk}
    Let $n$ be a non negative integer and $k$ be an integer. We define operators $\{E_{\pm n,k}\}_{(\pm n,k) \in \BZ^2 -\{(0,0)\}}$ as follows.
\begin{itemize}
    \item If $n\neq 0$ we set
    \[
        E_{n,k} =\omega_S^{\operatorname{gcd}(n,k) -1} f_{(l_1,\dots,l_n)}
    \]
    \[
         E_{-n,k} =\omega_S^{\operatorname{gcd}(n,k) -1} e_{(l_1,\dots,l_n)}
    \]
    where 
    \begin{equation}\label{eqn : di}
        l_i =  \left\lceil\frac{ k i}{n} \right\rceil - \left\lceil\frac{ k (i-1)}{n} \right\rceil  + \delta_i^n - \delta_i^1 
    \end{equation}
    for all $i = 1,\dots,n$. 

    \item If $n=0$ and $k>0$ we set
    \[
        E_{0,k}  \colon \dercat({\mD}) \longrightarrow \dercat({\mD\times S})
    \]
    to be the functor defined by tensoring with $\omega_S^{\otimes k -1} \otimes\univS^{\otimes k}$, where the tensor product is intended in the category of sheaves. 

    \item If $n=0$ and $k<0$, we define $E_{0,k}$ by tensoring with the sheaf $\omega_S^{\otimes -k -1} \otimes(\univS^-)^{\otimes -k}$, where the notation $\univS^-$ was defined in \eqref{eqn : u-}.
\end{itemize}
\end{definition}

\noindent As we mentioned in the introduction, recall that the elliptic Hall algebra $\mathbb{E}$ is generated by a set $\{e_{n,k}\}_{(n,k) \in \BZ^2 -\{(0,0)\}}$ \cite{Burban_2012}, $\cite{Schiffmann_2013}$. Motivated by the constructions in \cite{neguţ2022heckecorrespondencessmoothmoduli} we expect that the operators $E_{n,k}$ of Definition \ref{def : enk} induce a categorical action of $\mathbb{E}$. Let $\m = \bigsqcup_{d} \mD $.

\begin{conjecture}\label{conj 1}
    There exists an homomorphism
    \begin{equation}\label{eqn : homo in conjecture action}
        \mathbb{E} \longrightarrow \operatorname{Hom}(K(\m) , K(\m \times S))
    \end{equation}
    which induces an action of the algebra $\mathbb{E}$ on $K(\m)$ as in Definition 4.14 in \cite{neguţ2022heckecorrespondencessmoothmoduli}.
\end{conjecture}

\begin{remark}\label{rmk : q1q2q3}
    We can be more precise about the base rings. That is, the base ring $\BK$ of the algebra $\mathbb{E}$ has the form
    \[
        \BK = \BZ[q_1^{\pm},q_2^{\pm}]^{\operatorname{Sym}}_{[1],[2],[3], \dots}
    \]
    where the notation $\operatorname{Sym}$ refers to symmetric Laurent polynomials, and the localization is defined as follows. The base ring $\BK$ contains another conformal parameter $q_3$ such that 
    \begin{equation}\label{eqn : conformal parameters}
        q^{-1}_3= q_1q_2
    \end{equation}
    Then we set
    \[
        [n] = 1 + q_3 + q_3^{2} +  \dots  + q_3^{n-1} 
    \]
    In particular the homomorphism \eqref{eqn : homo in conjecture action} should send $q_1 \mapsto \omega_S$ and $q_2 \mapsto \det \univS$, so that we recover the relation \eqref{eqn : conformal parameters} by Lemma \ref{lem : q1q2q3 relation}.
\end{remark}

\noindent Remark \ref{rmk : Enk adds k to the weight} says that the operators $E_{n,k}$ raise the weight by $k = \sum l_i$. In particular, the following Conjecture is well posed.

\begin{conjecture}\label{conj 2}
There is an isomorphism 
    \begin{equation}
    (\Phi_{d + n,e} \times \operatorname{Id}_{S}) \circ E_{ n , k} \cong E_{ - k,  n} \circ \Phi_{d, e + k}
    \end{equation}
    of functors
    \[
        \dercat({\mD)_{-e - k}} \longrightarrow \dercat({\mE \times S)_{ d + n}}
    \]
    for all $e,d,n,k \in \BZ$. The same holds in the category of perfect complexes.
\end{conjecture}

\subsection{Commutation relations: proof over the smooth locus}

We apply the constructions of the previous Sections to a family of smooth curves on. More precisely, we can consider the following two equivalent constructions.
\begin{itemize}
    \item Restrict the family \eqref{eqn : family of curves} to the open smooth locus $B^{sm} \subset B$, and carry out the constructions of the previous Section

    \item Restrict the constructions of the previous Section to the open substacks $(\mD)^{sm},(\z_1)^{sm},(\z_2^\bullet)^{sm}$ of $\mD,\z_1,\z_2^\bullet$ parametrising line bundles on smooth curves.
\end{itemize}
We henceforth suppress the superscript $sm$ and we assume that our moduli spaces are constructed on the smooth loci. In particular, the same definition \ref{def : enk} yields operators $E_{n,k}$ in this setting. Moreover, over the smooth locus, $\univC$ is a line bundle on $\mD \times_B \mathcal{C}$. In particular, the Arinkin sheaf is the usual Poincaré line bundle.

\begin{proposition}\label{prop : identification of z1}
    There exists an isomorphism $\z_1 \cong \m_{d_1} \times_B \mathcal{C}$ such that the diagram 
    \[\begin{tikzcd}
	& {\z_1} \\
	{\m_{d_1} \times_B \mathcal{C}} & {\m_{d_1} \times S }
	\arrow[from=1-2, to=2-2]
	\arrow["\cong", from=2-1, to=1-2]
	\arrow["{\operatorname{id \times ev}}"', from=2-1, to=2-2]
\end{tikzcd}\]
commutes
\end{proposition}
\begin{proof}
     As in the previous Section, we denote as $(L_0 \subset_x L_1)$ the closed points of $\z_1$, and we let $d_i$ be the degree of $L_i$. Recall from Proposition \ref{prop : different universal objects} that $\univS_{d_1} = (\operatorname{id \times ev})_*(\univC_{d_1})$. Thus we have a fiber square 
    \[\begin{tikzcd}
	{\mathbb{P}_{\mD \times_B \mathcal{C}}(\univC_{d_1})} & {\mathbb{P}_{\mD \times S} (\univS_{d_1})} \\
	{\m_{d_1} \times_B \mathcal{C}} & {\m_{d_1} \times S}
	\arrow["\cong", from=1-1, to=1-2]
	\arrow["\cong", from=1-1, to=2-1]
	\arrow[from=1-2, to=2-2]
	\arrow[hook, "\operatorname{id \times ev}", from=2-1, to=2-2]
\end{tikzcd}\]
where the left vertical line is an isomorphism because $\univC_{d_1}$ is a line bundle. Then the identification $\z_1 \cong \BP_{\m_{d_1} \times S}(\univS_{d_1})$ ends the proof.
\end{proof}

\noindent  A closed point of $\z_n^\bullet$ is represented by a flag of the form $(L_0 \subset_x L_1 \dots \subset_x L_n)$. Over the smooth locus this implies the equality $L_i = L_0{(ix)}$ over the support curve of $L_0$ and $L_1$. In particular the forgetful map
    \[
        \z^\bullet_n \longrightarrow \z_{n-1}^\bullet  \qquad (L_0 \subset_x L_1 \dots \subset_x L_n) \mapsto (L_1 \subset_x \dots \subset_x L_n)
    \]
    is an isomorphism. It follows that we have isomorphism $\z_n^\bullet \cong \m_{d_n}\times_B \mathcal{C}$ for all $n$, where $d_n$ is the degree of $L_n$. These isomorphisms allow us to identify the operators $E_{n,k}$ with the Fourier--Mukai operators of the form.
    \begin{equation}\label{eqn : FM with roof zn}
        \begin{tikzcd}
	& {\linebundle_1^{l_1}\cdot\linebundle_2^{l_2} \cdots \linebundle_n^{l_n}} &&& {\linebundle_1^{l_1}\cdot\linebundle_2^{l_2} \cdots \linebundle_n^{l_n}} & \\
	& {\z_n^\bullet} &&& {\z_n^\bullet} \\
	\mD && {\mathcal{M}_{d+n} \times S} & \mD && {\mathcal{M}_{d-n} \times S}
	\arrow[dotted, from=1-2, to=2-2]
	\arrow[dotted, from=1-5, to=2-5]
	\arrow["{\pi^{(n)}_+}"', from=2-2, to=3-1]
	\arrow["{\pi^{(n)}_- \times \pi_S}", from=2-2, to=3-3]
	\arrow["{\pi^{(n)}_-}"', from=2-5, to=3-4]
	\arrow["{\pi^{(n)}_+ \times \pi_S}", from=2-5, to=3-6]
\end{tikzcd}
    \end{equation}
where we still denote by $\pi^{(n)}_{+}$ and $\pi^{(n)}_-$ the projections to the first and last factors respectively, and the degrees of the sheaves parametraised by $\z_n^\bullet$ are determined by $d$.

\begin{proposition}
    Let $n>0$ and $k\in \BZ$ be integers. Then the restriction of the functor $E_{n,k}$ from Definition \ref{def : enk} to the smooth locus is isomorphic to
    \begin{equation}\label{eqn : expression of Enk on smooth locus}
        \omega_S^{\otimes(\operatorname{gcd}(n,k) + n-1)} \boxtimes \operatorname{det} \univS_{d+n}^{\otimes n} \otimes (\pi^{(n)}_- \times \pi_S )_*(\linebundle_1^{l_1}\otimes \cdots \otimes\linebundle_{n}^{l_n} \otimes \pi^{(n) *}_+) 
    \end{equation}
    Similarly, the restriction of $E_{-n,k}$ to the smooth locus coincides with the functor
      \begin{equation}\label{eqn : expression of E-nk on smooth locus}
        \omega_S^{\otimes(\operatorname{gcd}(n,k)-1)} \boxtimes (\pi^{(n)}_+ \times \pi_S )_*(\linebundle_1^{l_1}\otimes \cdots \otimes\linebundle_{n}^{l_n} \otimes \pi^{(n) *}_-) 
    \end{equation}
    where in both expressions the exponents $l_i$ are the same as \eqref{eqn : di}.
\end{proposition}
\begin{proof}
 We have a fiber square
\[\begin{tikzcd}
	{\z_3^\bullet} & {\z_2^\bullet} & {(L_0\subset_x L_1 \subset_x L_2\subset_x L_3)} & {(L_1 \subset_x L_2\subset_x L_3)} \\
	{\z_2^\bullet} & {\z_1} & {(L_0\subset_x L_1 \subset_x L_2)} & {(L_1 \subset_x L_2)}
	\arrow["{p'_-}", from=1-1, to=1-2]
	\arrow["{p'_+}"', from=1-1, to=2-1]
	\arrow["{p_+}", from=1-2, to=2-2]
	\arrow[maps to, from=1-3, to=1-4]
	\arrow[maps to, from=1-3, to=2-3]
	\arrow[maps to, from=1-4, to=2-4]
	\arrow["{p_-}"', from=2-1, to=2-2]
	\arrow[maps to, from=2-3, to=2-4]
\end{tikzcd}\]
where all arrows are isomorphisms, and the relative dimensions of the vertical arrows is the same. In particular, there is an isomorphism of functors
\[
    p_{+*}^{'}p^{'*}_- =  p_{-*}p^{*}_+
\]
Then, composing with the projections from $\z_2^\bullet$ to the base moduli stack as in the diagram \eqref{eqn : zig zag} identifies the restriction of the operator $E_{\pm 3, k}$ to the smooth locus with the corresponding expression \eqref{eqn : expression of Enk on smooth locus} and \eqref{eqn : expression of E-nk on smooth locus}. Iterating this argument yields the desired equivalence for all $n$. 
\end{proof}

\noindent From now on, we will consider the expressions \eqref{eqn : expression of Enk on smooth locus} for the operators $E_{n,k}$ and \eqref{eqn : expression of E-nk on smooth locus} for the operators $E_{-n,k}$ as $n>0,k \in \BZ$, and we retain the prescription of Definition \ref{def : enk} for the operators $E_{0,k}$. We also drop the supscript $(n)$ in the notations of \eqref{eqn : FM with roof zn}. With all of these identifications at hand, we can rewrite the line bundles $\linebundle_i$ as sheaves on the base.

\begin{proposition}\label{prop : linebundles are easy}
    The relation 
        \begin{equation}\label{eqn : line bundles and qtilda}
             \linebundle_i \cong (\pi_+\times \pi_S)^*(\qtilde^{-i} \univC_d) \cong (\pi_- \times \pi_S)^*(\qtilde^{n-i}\univC_{d+n})
        \end{equation}
    holds on $\z_n^\bullet$ for all $n$. 
\end{proposition}
\begin{proof}
    The fiber of the line bundle $\linebundle_i$ at a closed point of $\z_n^\bullet$ represented by a flag of the form $(L_0 \subset_x L_1 \dots \subset_x L_n)$ is
   \begin{equation}\label{eqn : fiber of li in proof}
        L_i|_x \cong L_0|_x \otimes \mathcal{O}_X(ix)|_x \cong L_n|_x \otimes \mathcal{O}_{X}(-(n-i)x)|_x 
   \end{equation}
   where $X$ denotes the support of the sheaves in the flag. Observe that the fiber $\mathcal{O}_{X}(-x)|_x$ is canonically isomorphic to the cotangent space of $X$ at $x$. In particular, the right hand side of \eqref{eqn : fiber of li in proof} is exactly the fiber of the sheaves in the right hand side of \eqref{eqn : line bundles and qtilda}. Finally, this same arguments extends to arbitrary $T$--points in $\z_n^\bullet$ in the sense of Definition \ref{def : Hecke correspondences}.
\end{proof}

\begin{remark}
    Observe that the universal sheaf $\univC$ lives in the isotypic component of weight $1$ on $\mD \times _B \mathcal{C}$. This is consistent with what we observed in Remark \ref{rmk : Enk adds k to the weight}.
\end{remark}

\noindent We observe that the stacks $\z_n^\bullet$ are defined over the base, so we have a morphism $\pi_\mathcal{C} \colon \z_n^\bullet \rightarrow \mathcal{C}$ .

\begin{proposition}\label{prop : triangle property of poincare sheaf}
    Consider the diagram 
  \[\begin{tikzcd}
	{\mathcal{M}_{e+n} \times_B \mD} & {\z_n^\bullet \times_B \mD} & {\mE \times_B \mD} \\
	& {\mathcal{C} \times_B \mD}
	\arrow["{\pi_-\times \operatorname{id}}"', from=1-2, to=1-1]
	\arrow["{\pi_+ \times \operatorname{id}}", from=1-2, to=1-3]
	\arrow["{\pi_\mathcal{C} \times \operatorname{id}}", from=1-2, to=2-2]
\end{tikzcd}\]
    The relation
    \begin{equation}\label{eqn : broken dreams on Zn}
        (\pi_-\times \operatorname{id})^*\mathcal{P}_{d,e+n} = (\pi_+ \times \operatorname{id})^*\poincareDE \otimes (\pi_\mathcal{C} \times \operatorname{id})^*\univC_d^{\otimes n}
    \end{equation}
    holds on $\z_n^\bullet \times_B \mD$ for all $n$.
\end{proposition}

\begin{proof}
    We compute the fiber of the left hand side of the expression \eqref{eqn : broken dreams on Zn} at a closed point of the form $(L' ,(L_0 \subset_x L_1 \dots \subset_x L_n))$. If we denote as $X$ the support curve at this closed point and we let $L_0 = \mathcal{O}_X(\sum_i a_iy_i)$, then $L_{n} = \mathcal{O}_X(\sum_i a_iy_i + nx)$ and such fiber is
such fiber is
    \[
        \mathcal{P}_{d,e+n}|_{(L',L_n)} = \bigotimes_i L'|_{y_i}^{\otimes a_i} \otimes L'|_{x}^{\otimes n}
    \]
    this coincides with the fiber of the left hand side. The global expression for the Poincaré sheaf \eqref{eqn : expression of poincare} implies that this computation extends to an isomorphism of sheaves.
\end{proof}

\noindent \textbf{Main result. }From now on, we let $(n,k) \in \BN^2-\{(0,0)\}$ be two integers, and we explicitate the signs $(\pm n ,\pm 'k)$. In order to state and proof our main result, we introduce a renormalization of the operators $E_{\pm n,\pm' k}$.

\begin{definition}\label{def : etildas}
    We define the operators $\Etilde_{\pm n, \pm'k}$ as the composition 
    \[
       \dercat({\mD}) \xrightarrow{E_{\pm n, \pm'k}} \dercat({\mathcal{M}_{d\pm n} \times S}) \xrightarrow{(\operatorname{id \times ev})^*}\dercat({\mathcal{M}_{d\pm n} \times_B \mathcal{C}}) \xrightarrow{\qtilde^{\beta(\pm n,\pm' k)}} \dercat({\mathcal{M}_{d\pm n} \times_B \mathcal{C}}) 
    \]
    where the normalization $\beta(\pm n, \pm'k)$ is defined as follows. If $n,k \geq  0$ are both nonzero we set
    \begin{itemize}
    
        \item $\beta(n,k) = -n$

        \item $\beta(n,-k) = -n-k$

        \item $\beta(-n,k) = 0$

        \item $\beta(-n,-k) = -k$
    \end{itemize}
    On the coordinate lines we set
    \begin{itemize}
        \item $\beta(0,\pm k) =0$
        \item $\beta(n,0) = -1$
        \item $\beta(-n,0)= n-1$
    \end{itemize}
\end{definition}

\noindent The operators $\Tilde{E}_{n,k}$ satisfy similar relations as the operators $E_{n,k}$ after restriction to the universal curve. In light of Conjecture \ref{conj 1} we then expect these operators to induce an action of a quotient of the elliptic Hall algebra on the restriction to the universal curve over the smooth locus. \newline

\noindent We define the functions $\alpha(\pm n ,\pm 'k)$ and $\gamma(\pm n ,\pm 'k)$ as follows. First, we set $\alpha(0 ,\pm 'k)=0$. If $n\neq 0$ we define $\alpha(\pm n ,\pm 'k)$ to be the following weighted sum of the exponents $l_i$ from Definition \ref{def : enk}
    \[
        \alpha(\pm n, \pm'k) =  - \sum_{i=1}^n i \left( \left\lceil\frac{ \pm 'k i}{n} \right\rceil - \left\lceil\frac{ \pm 'k (i-1)}{n} \right\rceil  + \delta_i^n - \delta_i^1 \right) 
    \]
Such expression only depends on the sign $\pm'$ in the second entry. More explicitly, we have the closed formula
    \[
    \alpha(\pm n, \pm'k) = \alpha(n,\pm 'k) =
        \begin{dcases}
             0 & \text{ if } n=0 \\
         \frac{1}{2}\left( -nk -k -n -\operatorname{gcd}(n,k) \right) +1 & \text{if } n\neq 0 \text{ and } \pm' = +\\
        \frac{1}{2}\left( nk +k -n -\operatorname{gcd}(n,k) \right) +1 & \text{if } n\neq0 \text{ and } \pm' = - 
        \end{dcases}
    \]
Finally, we let
\[
    \gamma(\pm n, \pm'k)  = \alpha(n, \pm'k)  + \beta(\pm n, \pm'k) 
\]
where $\beta(\pm n, \pm'k) $ is the normalization in Definition \ref{def : etildas}. We are interested in the behaviour of $\gamma(\pm n,\pm'k)$ under the operation of rotation by $90^\circ$ in the plane. In particular, a direct check using the above explicit formulas yield the following relations.

\begin{lemma}\label{lem : combinatorial hell}
    The function $\gamma(\pm n, \pm'k)$ satisfies the following identities for all $(n,k) \in \BN^2 -\{(0,0)\}$ 
    \begin{enumerate}
        \item $\gamma(n,k) + n = \gamma(-k,n)$
        \item $\gamma(n,-k) +n =  \gamma(k,n) + nk + k$
        \item $\gamma(-n,-k) -nk = \gamma(k,-n) -nk + k$
        \item $\gamma(-n,k) +nk = \gamma(-k,-n)$
    \end{enumerate}
\end{lemma}

\noindent We now state and prove the main result. In order to lighten the notation, we leave the signs implicit in the statement.

\begin{theorem}\label{thm}
    Let $e,d,n,k \in \BZ$ be integers such that $(n,k) \neq(0,0)$. There is an isomorphism 
    \begin{equation}\label{eqn : thm equation}
    (\Phi_{d + n,e} \times \operatorname{Id_{\mathcal{C}}}) \circ \Etilde_{ n , k} \cong \Etilde_{ - k,  n} \circ \Phi_{d, e + k}
    \end{equation}
    of functors
    \[
        \dercat({\mD)_{-e - k}} \longrightarrow \dercat({\mE \times_{B} \mathcal{C})_{ d + n}}
    \]
\end{theorem}

\begin{proof}
    We have already observed that both sides of the equation \eqref{eqn : thm equation} live  above the displayed isotypic components. Thus we prove the Theorem by realising such functors as Fourier--Mukai transforms on $\mD\times_B \mE \times_B \mathcal{C}$, and showing that the corresponding kernels are isomorphic. As before, we assume that $k$ is a non--negative integer, and we remember the sign $\pm' k$. We carry out the computation explicitly in the case $n > 0$, as the other cases are analogous. \newline
    
    \hspace{1 cm}
    
     \noindent \textbf{Computation of $(\Phi_{d + n,e} \times \operatorname{Id_{\mathcal{C}}}) \circ \Etilde_{ n , \pm k}$.} We display the computation by considering the composition $(\Phi_{d + n,e} \times \operatorname{Id_{\mathcal{C}}}) \circ \Etilde_{ n , \pm k}$. The restriction to the universal curve in Definition \ref{def : etildas} commutes with the quarter turn $\Phi_{e,d+n}$. In particular, we have 
    \begin{equation}\label{eqn : random thing that i will need una tantum}
        (\Phi_{d + n,e} \times \operatorname{Id_{\mathcal{C}}}) \circ \Etilde_{ n , \pm k} = \qtilde^{\otimes \beta(n,\pm k)}  (\operatorname{ev \times id}_{\mE})^* \circ (\Phi_{d + n,e} \times \operatorname{id}_S) \circ E_{n,\pm k}
    \end{equation}
    Consider the diagram
    \[\begin{tikzcd}
	&&& {\mE \times_B\mathcal{M}_{d} \times_B \mathcal{C}} && \\
	&&& {\mE \times_B\mathcal{M}_{d} \times S} \\
	&&& {\mE \times_B \z^\bullet_n} \\
	&& {\mE \times_B\mathcal{M}_{d+n} \times S} && {\z^\bullet_n} \\
	{\mE \times_B \mathcal{C}} & {\mE \times S} && {\mathcal{M}_{d+n} \times S} && \mD
	\arrow[hook, " \operatorname{id}_{\mE \times \mD}\times \operatorname{ev}",from=1-4, to=2-4]
	\arrow["\operatorname{pr}_{\mE \times S}"',curve={height=36pt}, from=2-4, to=5-2]
	\arrow["\operatorname{pr}_{\mD}",curve={height=-35pt}, from=2-4, to=5-6]
	\arrow["{\operatorname{id}\times \pi_+ \times \pi_S}", from=3-4, to=2-4]
	\arrow["{\operatorname{id} \times \pi_- \times \pi_S}"', from=3-4, to=4-3]
	\arrow[from=3-4, to=4-5]
	\arrow[ from=4-3, to=5-2]
	\arrow[from=4-3, to=5-4]
	\arrow["{\pi_- \times \pi_S}"', from=4-5, to=5-4]
	\arrow["{\pi_+}"', from=4-5, to=5-6]
	\arrow[hook, from=5-1, to=5-2]
\end{tikzcd}\]
Under the ususl rules of compositions of Fourier--Mukai transforms, we can find an object $\mathcal{K}_{n,\pm k}$ in $\dercat({\mE \times_B \mD \times S})$ such that
\[
    (\Phi_{e,d+n} \times \operatorname{id}_S) \circ E_{n,\pm k} =\operatorname{pr}_{\mE \times S, *}(\mathcal{K}_{n,\pm k} \otimes \operatorname{pr}^*_{\mD})
\]
More precisely, the kernel $\mathcal{K}_{n,\pm k} $ is
\begin{equation}\label{eqn : preliminary expression} 
     ({\operatorname{id}\times \pi_+ \times \pi_S})_*( \omega_S^{\otimes(\operatorname{gcd}(n,k)-1)} \otimes (\omega_S\otimes \operatorname{det} \univS_{d+n})^{\otimes n} \otimes \mathcal{P}_{d+n,e} \otimes \linebundle_1^{\otimes l_1} \otimes \cdots \otimes \linebundle_n^{\otimes l_n})=
\end{equation}
\[
       ({\operatorname{id}\times \pi_+ \times \pi_S})_*(\omega_S^{\otimes(\operatorname{gcd}(n,k)-1)} \otimes \qtilde^{\otimes n} \otimes \mathcal{P}_{d+n,e} \otimes \linebundle_1^{\otimes l_1} \otimes \cdots \otimes \linebundle_n^{\otimes l_n})
\]
where the second equality comes from Lemma \ref{lem : q1q2q3 relation}. In the above expression, we observe that Proposition \ref{prop : identification of z1} and the following identification $\z_n^\bullet \cong \mD \times _B \mathcal{C}$ tell us that the projection $\operatorname{id}\times \pi_+ \times \pi_S$ is identified with the embedding of the universal curve $\operatorname{id}_{\mE \times \mD}\times \operatorname{ev}$. Under this identification, and by means to Propositions \ref{prop : linebundles are easy} and \ref{prop : triangle property of poincare sheaf}, we can simplify \eqref{eqn : preliminary expression} to
\begin{equation}\label{eqn : kernel on S}
   \mathcal{K}_{n,\pm k}  =  (\operatorname{id}_{\mE \times \mD} \times \operatorname{ev})_*( \omega_S^{\otimes(\operatorname{gcd}(n,k)-1)} \otimes  \poincareDE \otimes \univC_e^{\otimes n} \otimes \univC_d^{\otimes (\pm k)} \otimes \qtilde ^{\otimes \alpha(n,\pm k)+n})
\end{equation}
 According to \eqref{eqn : random thing that i will need una tantum}, we can obtain the kernel of the operator $ (\Phi_{d + n,e} \times \operatorname{Id_{\mathcal{C}}}) \circ \Etilde_{ n , \pm k} $ by pulling back \eqref{eqn : kernel on S} again via $\operatorname{id}_{\mE \times \mD} \times \operatorname{ev}$, and multiplying by $\qtilde^{\beta(n,\pm k) }$ as in Definition \ref{def : etildas}. This yields 
\begin{equation}\label{eqn : proof first case}
    \qtilde^{\otimes \beta(n,\pm k) } \otimes (\operatorname{id}_{\mE \times \mD} \times \operatorname{ev})^* (\operatorname{id}_{\mE \times \mD} \times \operatorname{ev})_*\Big(\omega_S^{\otimes(\operatorname{gcd}(n,k)-1)} \otimes\poincareDE \otimes \univC_e^{\otimes n} \otimes \univC_d^{\otimes (\pm k)} \otimes \qtilde ^{\otimes \alpha(n,\pm k) +n}\Big)
\end{equation}
\[
     (\operatorname{id}_{\mE \times \mD} \times \operatorname{ev})^* (\operatorname{id}_{\mE \times \mD} \times \operatorname{ev})_*\Big(\omega_S^{\otimes(\operatorname{gcd}(n,k)-1)} \otimes\poincareDE \otimes \univC_e^{\otimes n} \otimes \univC_d^{\otimes (\pm k)} \otimes \qtilde ^{\otimes \gamma(n,\pm k) +n }\Big)
\]
where we used Lemma \ref{lem : q1q2q3 relation} to incorporate the tensor factor in the bracket, and $\gamma$ is the function defined before.

\hspace{1 cm}

\noindent \textbf{The kernel of $\Etilde_{ 0,  n} \circ \Phi_{d, e }$. }The right hand side is easier to compute if $k=0$. In this case, according to Definition \ref{def : enk} and \ref{def : etildas}, the functor $\Etilde_{ 0,  n} \circ \Phi_{d, e }$ is simply given by
\begin{equation}\label{eqn : proof k is 0}
     (\operatorname{id}_{\mE \times \mD} \times \operatorname{ev})^* (\operatorname{id}_{\mE \times \mD} \times \operatorname{ev})_*(\omega_S^{\otimes n -1} \otimes\poincareED \otimes \univC^{\otimes n})
\end{equation}
The explicit expression \eqref{eqn : expression of poincare} shows that the Poincaré sheaf is symmetric under the operation
\[
    \tau \colon \mD \times_B \mE \longrightarrow \mE \times_B \mD
\]
which switches the degrees, so that $\poincareDE \cong \tau^*(\poincareED)$. Thus, this expression \eqref{eqn : proof k is 0} matches \eqref{eqn : proof first case}.

\hspace{1 cm}

\noindent \textbf{The kernel of $\Etilde_{ \mp k,  n} \circ \Phi_{d, e \pm k}$. }In the case $k \neq 0$ we can treat the composition on the right hand side of \eqref{eqn : thm equation} similarly as before. Retaining the same notations as in the above computation, we find that $\Etilde_{ \mp k,  n} \circ \Phi_{d, e \pm k}$ is equivalent to a Fourier--Mukai transform whose kernel is 
\begin{equation}
    (\operatorname{id}_{\mE \times \mD} \times \operatorname{ev})^*  (      \operatorname{id}_{\mE \times \mD}\times \operatorname{ev})_*(\omega_S^{\otimes(\operatorname{gcd}(n,k)-1)} \otimes \poincareED \otimes \univC_e^{\otimes n} \otimes \univC_d^{\otimes (\pm k)} \otimes \qtilde ^{\otimes \gamma(\mp k ,n) + \delta_{\mp}^+ \cdot(nk +k) })
\end{equation}
where the integer $\gamma(\mp k,n)$ is obtained by summing the exponents of the line bundles $\linebundle_i$'s as before. More explicitly, $nk$ occurring in the case $\mp = +$ is due to the rightmost equality in Proposition \ref{prop : linebundles are easy}, and the summand $k$ is the from \eqref{eqn : expression of Enk on smooth locus}. Finally, Lemma \ref{lem : combinatorial hell} tells us
 \begin{equation}\label{eqn : gamma equation}
    \gamma(n, k) +n  = \gamma(- k ,n) \quad \text{and} \quad \gamma(n,-k)+n = \gamma(k,n) + nk + k
 \end{equation}
 so the kerneks match.

 \hspace{1cm}

 \noindent \textbf{The general case.} The general case is treated similarly. In particular, Lemma \ref{lem : combinatorial hell} implies that the exponents of the universal sheaves in the expression of the Kernels match, and the relation \eqref{eqn : gamma equation} holds in every quadrant.
\end{proof}

\newpage
\bibliographystyle{abbrv}
\bibliography{biblio}

\end{document}